\documentclass[11pt,a4paper,reqno]{amsart}

\usepackage[T1]{fontenc} 
\usepackage[utf8]{inputenc}
\usepackage{lmodern}
\usepackage[margin=27mm]{geometry} 
\usepackage{microtype}
\usepackage{amsmath,amssymb,amsfonts,mathtools}
\usepackage{bm}
\usepackage{booktabs}
\usepackage{enumitem}
\usepackage[numbers,sort&compress]{natbib}
\usepackage[hidelinks]{hyperref}

\newtheorem{theorem}{Theorem}[section]
\newtheorem{lemma}[theorem]{Lemma}

\newtheorem{corollary}[theorem]{Corollary}
\theoremstyle{definition}
\newtheorem{definition}[theorem]{Definition}

\theoremstyle{remark}
\newtheorem{remark}[theorem]{Remark}

\newcommand{\R}{\mathbb{R}}
\newcommand{\e}{\mathrm{e}}
\newcommand{\ad}{\operatorname{ad}}
\newcommand{\rank}{\operatorname{rank}}
\newcommand{\spanop}{\operatorname{span}}

\newcommand{\D}{\mathrm{D}}
\newcommand{\norm}[1]{\left\lVert #1\right\rVert}
\newcommand{\abs}[1]{\left\lvert #1\right\rvert}
\newcommand{\eps}{\varepsilon}
\newcommand{\Bc}{B_{\mathrm c}}
\newcommand{\Ac}{A_{\mathrm c}}
\allowdisplaybreaks[2]
\numberwithin{equation}{section}

\begin{document}

\title[Quantitative feedback-linearization margins]
{Quantitative Feedback-Linearization Margins under Involutivity Defects}
\author{Robert Vrabel}
\address{Institute of Applied Informatics, Automation, and Mechatronics,
Faculty of Materials Science and Technology,
Slovak University of Technology in Bratislava,
Jana Bottu 25, 917 24 Trnava, Slovakia}
\email{robert.vrabel@stuba.sk}

\begin{abstract}
Exact state-feedback linearization of a single-input nonlinear system requires
both a full-rank Lie-bracket family and an involutive distribution generated by
all but its last member. This paper quantifies what remains possible when
involutivity holds only approximately. In a fixed adapted coordinate chart, a
higher-order Frobenius defect measures the transverse components of Lie
brackets and their derivatives. Radial transport constructs a scalar output
whose failure to annihilate the distribution is controlled by that defect.
The same estimate yields simultaneous lower margins for the observation-map
Jacobian and the feedback gain, a quantitatively specified
injectivity neighborhood, and a bound on the residual left after feedback
transformation to an integrator chain. A Lyapunov estimate converts these
bounds into a sufficient condition for local exponential stabilization.
At a drift equilibrium coinciding with the radial center, exact pointwise
regularity and a quadratic residual yield local exponential stabilization
without a small-defect hypothesis.
A three-dimensional model provides closed-form rank, coordinate, and feedback
margins in a genuinely noninvolutive regime. The result connects one
geometric defect to the regularity and performance of the complete feedback
construction.
\end{abstract}

\subjclass[2020]{Primary 93B18, 93C10; Secondary 58A30, 93D15}
\keywords{Nonlinear control, approximate feedback linearization,
involutivity, Frobenius defect, Lie brackets, Lyapunov stability}
\maketitle

\section{Introduction}
\label{sec:introduction}

\subsection*{Why small geometric defects matter}

Feedback linearization replaces the dynamics of a nonlinear control system by
those of a chain of integrators through a nonlinear change of state coordinates
and a regular input transformation. In the ideal case, linear controller
design can then be carried out in the new coordinates. Two questions must be
answered before such a transformation can actually be used: do the proposed
coordinates distinguish nearby physical states, and does the feedback law
avoid division by a quantity that could vanish? These are separate questions.
A small formal error in a normal form does not, by itself, settle either of
them.

The classical geometric theory answers these questions under exact structural
conditions. For single-input control-affine systems, the fields obtained by
successively commuting the drift with the input direction must have full
rank, and a certain codimension-one distribution must be involutive. The
latter condition means that the Lie bracket of any two vector fields tangent
to the distribution is again tangent to it. By the Frobenius theorem, such a
distribution has local hypersurfaces tangent to all its directions. A scalar
function constant on these hypersurfaces provides the output from which the
linearizing coordinates are built.

The classical foundations include \cite{Krener1973,JakubczykRespondek1980,
Su1982,IsidoriKrener1982,HuntSuMeyer1983,Isidori1995}. Their approximate
counterparts include coordinate and input--output approximations,
normal-form methods, and homotopy and least-squares integration of nearly
integrable distributions
\cite{Krener1984,Hauser1991,HauserSastryKokotovic1992,GuzzellaIsidori1993,
XuHauser1995,BanaszukHauser1996,BanaszukSwiechHauser1996,SluisEtAl1996,
GuardabassiSavaresi2001}. In particular, Banaszuk and Hauser
\cite{BanaszukHauser1996} established a homotopy approach in which
antiexact components of a characteristic one-form control departures from
a feedback-linearizable normal form. Thus, the principle that a sufficiently
small involutivity defect leads to approximate linearization has a substantial
history.

Geometric feedback equivalence is also an active topic beyond the classical
single-input regular-feedback setting. Recent examples include feedback
linearization of nonlinear differen\-tial-algebraic systems
\cite{Chen2022}, nonregular feedback transformations of multi-input systems
\cite{NicolauRespondekLi2022}, feedback linearization with disturbance
channels \cite{HongKimLee2024}, and constructive dynamic-feedback
linearization using successive prolongations
\cite{NicolauRespondekLi2025}; see also \cite{Levine2025} for related
geometric conditions in differential flatness. These problems use different
notions of feedback equivalence, but illustrate the continuing role of
Lie-bracket distributions and their integrability properties.

\subsection*{What is quantified in this paper}

The question addressed here concerns \emph{implementation margins} for
approximate \emph{regular static state-feedback} linearization. Assume that
an adapted coordinate system represents the relevant distribution by vector
fields with fixed horizontal components. The component of their mutual Lie
brackets transverse to the distribution measures the failure of
involutivity. We control this component and its derivatives up to order
\(n-1\), where \(n\) is the state dimension. This higher-order norm is the
single geometric perturbation parameter of the theorem.

There are four stages. First, radial transport produces a scalar output that
is almost constant in the distribution directions. Second, commutator
identities translate this approximation into two positive margins: one for
the smallest singular value of the observation-map Jacobian and one for the
input coefficient in the last observation-coordinate equation. Third,
these margins make the nonlinear coordinates locally invertible and the
feedback denominator nonzero, while bounding the residual terms in the
transformed integrator chain. Finally, a quadratic Lyapunov function shows
that the residual is too small to destroy local exponential stability when
the defect lies below an explicit sufficient threshold.

The proof can therefore be read through the conceptual chain
\begin{equation}
\label{eq:intro-chain}
\begin{gathered}
\text{small Frobenius defect}
\Longrightarrow \text{approximately invariant output}\\
\Longrightarrow \text{regular coordinates and feedback}\\
\Longrightarrow \text{small transformed residual}
\Longrightarrow \text{local closed-loop stability}.
\end{gathered}
\end{equation}
Here \emph{regular coordinates} means a locally invertible observation map,
and \emph{regular feedback} means a nonvanishing denominator. Both properties
are accompanied by quantitative lower bounds, not only nonzero values at a
single state. The theorem also supplies an injectivity radius, so local
nonsingularity is converted into a concrete neighborhood on which the
inverse transformation is controlled.

The contribution is this \emph{simultaneous defect-to-margin estimate}. It
complements earlier homotopy, least-squares, and normal-form analyses by
propagating a single higher-order Frobenius defect through the observation
map, feedback gain, residual normal form, and Lyapunov stability condition.
The construction is local and quantitative on a fixed adapted chart with
specified regularity, rank, and transversality data. The final example
computes all three principal margins---rank, Jacobian, and feedback gain---
on an operating region where the distribution is genuinely noninvolutive.

The paper proceeds from geometric definitions and an elementary illustrative
distribution to the radial transport estimate, the main feedback theorem,
the stability consequence, and the worked three-dimensional model.

\section{Geometric setup and graph-normalized defect}
\label{sec:setup}

For readers from differential geometry, the main object is a rank-\(n-1\)
subbundle of the state tangent bundle; for readers from control theory, it is
the space of directions generated by the input vector field and its first
\(n-2\) commutators with the drift. We use a fixed Euclidean metric in the
adapted chart when measuring vector and matrix norms. The small parameter
below does not refer to an external disturbance: it quantifies an internal
failure of a structural condition.

Throughout the paper, we assume that \(n\geq3\).  When \(n=2\), the
feedback-linearization distribution is one-dimensional and therefore
automatically involutive, so the finite-involutivity-defect question studied
here is nontrivial only from dimension three onward.

Consider the single-input control-affine system
\begin{equation}
	\label{eq:system}
	\dot \xi
	=
	f(\xi)+g(\xi)u,
	\quad
	\xi\in\mathcal U\subset\R^n,
\end{equation}
where
\[
	f,g\in C^{2n}(\mathcal U).
\]
Fix a point \(\xi_0\in\mathcal U\), and define the iterated vector fields
\[
	X_j
	=
	\ad_f^jg,
	\quad
	X_0=g,
	\quad
	X_{j+1}=[f,X_j].
\]
The feedback-linearization distribution is
\[
	\Delta(\xi)
	= 
	\spanop
	\left\{
	X_0(\xi),\ldots,X_{n-2}(\xi)
	\right\}.
\]
This distribution is also referred to as the characteristic distribution in
the approximate-linearization literature.

The classical local feedback-linearization theorem requires
\begin{equation}
	\label{eq:classical-rank}
	\rank
	\bigl[
	X_0(\xi)\ \cdots\ X_{n-1}(\xi)
	\bigr]
	=
	n
\end{equation}
together with involutivity of \(\Delta\); see
\cite{JakubczykRespondek1980,Isidori1995,HuntSuMeyer1983}.
We retain a quantitative form of the rank condition but replace exact
involutivity by a small-defect hypothesis.

For clarity, \(B_R^{\,m}:=\{x\in\R^m:\norm{x}<R\}\) denotes the
open Euclidean ball of radius \(R>0\); \(S>0\) is a second radius. The
notation \(A\Subset\mathcal U\) means that the closure
\(\overline A\) is compact and contained in the open set \(\mathcal U\). The notation \(\D\varphi\) denotes the
Jacobian of a differentiable map \(\varphi\), and
\(L_Xh=\D h\,X\) is the derivative of a scalar function in the
direction of a vector field \(X\).

Let
\begin{equation}
	\label{eq:adapted-chart}
	Q_{R,S}
	:=
	B_R^{\,n-1}\times(-S,S),
	\quad
	\overline{Q}_{R,S}\Subset\mathcal U,
\end{equation}
be an adapted coordinate neighborhood of \(\xi_0\), with coordinates
\[
(x,s)\in\R^{n-1}\times\R.
\]
After a translation of the adapted coordinates, we assume that
\(\xi_0\) corresponds to \((x,s)=(0,0)\).  All vector fields below are
identified with their representations in this chart.  Assume that
\(\Delta\) has constant rank \(n-1\) on
\(\overline{Q}_{R,S}\) and is uniformly transverse to the \(s\)-axis.
It can then be represented by the normalized graph frame
\begin{equation}
	\label{eq:graph-frame}
	Y_i
	=
	\frac{\partial}{\partial x_i}
	+
	a_i(x,s)\frac{\partial}{\partial s},
	\quad
	i=1,\ldots,n-1.
\end{equation}
The normalization of the horizontal components removes the arbitrary
pointwise scaling of a general frame.
The functions \(a_i\) are the uniquely determined vertical components of
the normalized frame: the first \(n-1\) coordinates of \(Y_i\) form the
\(i\)th Euclidean basis vector, while \(a_i\) records the corresponding
motion in the remaining coordinate \(s\). The construction assumes
transversality to this vertical direction, so these coefficients exist
smoothly throughout the chart.

For a scalar-, vector-, or matrix-valued function \(\varphi\), we use
\begin{equation}
	\label{eq:Cq-norm}
	\norm{\varphi}_{C^q(K)}
	:=
	\max_{0\leq k\leq q}
	\sup_{y\in K}
	\norm{\D^k\varphi(y)}_{\mathrm{op}},
\end{equation}
where \(\D^0\varphi:=\varphi\), and the operator norm of every multilinear
derivative is induced by the Euclidean norms on its arguments and by the
Euclidean norm, or the induced matrix norm, on its range.

A direct calculation gives
\[
	[Y_i,Y_j]
	=
	F_{ij}(x,s)\frac{\partial}{\partial s},
\]
where
\[
	F_{ij}
	=
	\partial_{x_i}a_j
	-
	\partial_{x_j}a_i
	+
	a_i\partial_sa_j
	-
	a_j\partial_sa_i.
\]

\begin{definition}
	\label{def:involutivity-defect}
	For an integer \(q\geq0\), define
	\begin{equation}
		\label{eq:defect}
		\eps_q
		\bigl(
		\Delta;\overline{Q}_{R,S}
		\bigr)
		:=
		\max_{1\leq i,j\leq n-1}
		\norm{F_{ij}}_
		{C^q(\overline{Q}_{R,S})}.
	\end{equation}
\end{definition}

The defect vanishes if and only if the normalized graph frame is involutive.
Geometrically,
\[
F_{ij}\frac{\partial}{\partial s}\bmod\Delta
\]
is the coordinate representation of the Frobenius tensor, also called
the Levi form of the distribution in related geometric settings,
\[
	\mathfrak F_\Delta(V,W)
	=
	[V,W]\bmod\Delta,
	\quad
	V,W\in\Gamma(\Delta).
\]

\subsection*{An elementary picture of the defect}

In three coordinates \((x_1,x_2,s)\), consider the two directions
\[
Y_1=\partial_{x_1},\qquad
Y_2=\partial_{x_2}+\kappa x_1\partial_s,
\qquad \kappa\in\R.
\]
Their Lie bracket is \([Y_1,Y_2]=\kappa\partial_s\). Hence, for
\(\kappa\ne0\), following the two directions in opposite orders produces
a small displacement out of the plane they span: this is the geometric
obstruction to a common exact first integral. Here the graph-normalized
defect is \(\eps_q=|\kappa|\) on a bounded coordinate neighborhood for
every nonnegative integer \(q\). Nevertheless the function
\[
h(x_1,x_2,s)=s-\frac{\kappa}{2}x_1x_2
\]
satisfies
\[
Y_1h=-\frac{\kappa}{2}x_2,
\qquad
Y_2h=\frac{\kappa}{2}x_1.
\]
Thus \(h\) is not an exact first integral, but its directional errors and
their derivatives are proportional to the bracket defect. In the general
theory, radial transport produces an analogous function for variable
coefficients and provides precisely the higher-order estimates needed by
feedback linearization. This example concerns only a distribution; the
control-system construction comes next.

\begin{remark}
	\label{rem:chart-dependence}
	The numerical value of
	\(\eps_q(\Delta;\overline{Q}_{R,S})\) depends on the selected adapted
	chart and on the graph normalization. This is unavoidable in a local
	quantitative theorem unless a metric, a connection, and a frame
	normalization are prescribed. Under suitable uniform bounds on adapted-chart
	transitions, their inverses, and the associated transversality constants,
	the corresponding defect norms
	can be compared up to chart-dependent constants. No such comparison is used
	in the analysis below, which is carried out entirely in one fixed adapted
	chart. The role of \eqref{eq:defect} is therefore not to define a globally
	invariant scalar, but to provide a directly computable local representative
	of the Frobenius defect in a fixed normalized chart.

	For a parameterized family of systems, a uniform robustness interpretation
	requires the adapted chart, the chart-transition bounds, the graph-frame
	bounds, and the rank and transversality margins to be chosen uniformly over
	the family. Smallness of \(\eps_q\) alone is not intended to replace these
	uniform data.
\end{remark}

Accordingly, throughout the remainder of the paper, the term \emph{defect}
refers to the graph-normalized involutivity defect
\eqref{eq:defect} in the fixed adapted chart \eqref{eq:adapted-chart}.

We impose the following uniform hypotheses on
\(\overline{Q}_{R,S}\).

\begin{enumerate}[label=(A\arabic*),leftmargin=*]
	\item
	\label{ass:regularity}
	The graph coefficients and the relevant vector fields satisfy
	\[
		\max_{1\leq i\leq n-1}
		\norm{a_i}_{C^{n+1}(\overline{Q}_{R,S})}
		\leq M_a,
\]
	and
	\begin{equation}
		\label{eq:field-bounds}
		\norm{f}_{C^n(\overline{Q}_{R,S})}
		+
		\sum_{j=0}^{n-1}
		\norm{X_j}_{C^n(\overline{Q}_{R,S})}
		\leq M_f.
	\end{equation}
	
	\item
	\label{ass:characteristic-frame}
	For \(j=0,\ldots,n-2\),
	\[
		X_j
		=
		\sum_{i=1}^{n-1}
		b_{ji}Y_i.
\]
	Let
	\[
		B(x,s)
		:=
		\bigl[b_{ji}(x,s)\bigr]_
		{\substack{j=0,\ldots,n-2\\ i=1,\ldots,n-1}}.
\]
	There exist constants \(M_B>0\) and \(\beta>0\) such that
	\begin{equation}
		\label{eq:B-bounds}
		\norm{B}_{C^n(\overline{Q}_{R,S})}
		\leq M_B,
		\quad
		\sigma_{\min}\bigl(B(x,s)\bigr)
		\geq\beta
	\end{equation}
	for every \((x,s)\in\overline{Q}_{R,S}\).
	
	\item
	\label{ass:transversality}
	The final iterated bracket admits the decomposition
	\begin{equation}
		\label{eq:Xn-decomposition}
		X_{n-1}
		=
		\sum_{i=1}^{n-1}
		c_iY_i
		+
		\tau\frac{\partial}{\partial s},
	\end{equation}
	where, for some constants \(M_X>0\) and \(\gamma>0\),
	\begin{equation}
		\label{eq:transversality-margin}
		\norm{c}_{C^n(\overline{Q}_{R,S})}
		+
		\norm{\tau}_{C^n(\overline{Q}_{R,S})}
		\leq M_X,
		\quad
		\abs{\tau(x,s)}
		\geq\gamma.
	\end{equation}
\end{enumerate}

The roles of these assumptions are distinct. The bound on the graph
coefficients controls radial transport and its derivatives. The matrix
\(B\) expresses the first \(n-1\) iterated control directions in the
normalized frame; its smallest singular value \(\beta\) prevents them
from becoming dependent. The coefficient \(\tau\) of the last bracket in
the transverse direction measures what is still missing from the span of
those first \(n-1\) fields. Its lower margin \(\gamma\) completes the
full-rank condition. As a result, the theorem can distinguish a failure of
involutivity from a failure of rank, which would require separate treatment.

These hypotheses are stronger than the pointwise full-rank condition: they
impose uniform coefficient, derivative, rank, and transversality bounds on
the compact adapted neighborhood. These uniform data determine the constants
in the estimates below.

Assumptions~\ref{ass:characteristic-frame} and
\ref{ass:transversality} provide a uniform quantitative form of the
full-rank condition \eqref{eq:classical-rank}. In particular, the ordered
frame
\[
	\mathcal X
	=
	\bigl[
	X_{n-1}\ X_{n-2}\ \cdots\ X_0
	\bigr]
\]
is nonsingular on \(Q_{R,S}\) and has a positive lower singular-value
bound depending only on \(\beta\), \(\gamma\), \(M_X\), and the fixed
chart-normalization bounds. Since \(Q_{R,S}\) is connected and
\(\abs{\tau}\geq\gamma>0\), the sign of \(\tau\) is constant on
\(Q_{R,S}\).

Finally, choose inner radii
\begin{equation}
	\label{eq:inner-radii}
	0<r<R,
	\quad
	0<s_0<S,
\end{equation}
such that
\begin{equation}
	\label{eq:radial-admissibility}
	s_0+\sqrt{n-1}\,rM_a<S.
\end{equation}
We write
\[
	P_{r,s_0}
	:=
	B_r^{\,n-1}\times(-s_0,s_0).
\]
Condition \eqref{eq:radial-admissibility} guarantees that the radial
horizontal lifts used in Section~\ref{sec:frobenius}, initiated in
\(P_{r,s_0}\), remain inside the outer coordinate neighborhood
\(Q_{R,S}\) for the entire transport interval.
	
\section{A higher-order radial Frobenius estimate}
\label{sec:frobenius}

An exact first integral \(h\) of an involutive codimension-one
distribution satisfies the overdetermined system \(Y_i h=0\) for all
\(i\). In the noninvolutive case these equations are generally incompatible:
if \(Y_i h=Y_j h=0\), their commutator also annihilates \(h\), while
\([Y_i,Y_j]\) has a transverse component. Our replacement is to solve one
radial initial-value problem, use its initial-value coordinate as \(h\), and
bound the resulting incompatibility by the Frobenius defect. This avoids
solving a mutually inconsistent family of first-order partial differential
equations.

The radial construction is developed in two steps.
Lemma~\ref{lem:radial-flow-regularity} establishes smooth parameter
dependence and uniform bounds for the transport map, while
Lemma~\ref{lem:radial-frobenius} converts the transverse Lie-bracket defect
into the complete \(C^q\)-estimate for the annihilation error used in the
feedback-linearization argument.

\begin{lemma}
	\label{lem:radial-flow-regularity}
	Let \(0\leq q\leq n-1\), and assume
	\[
		\max_{1\leq i\leq n-1}
		\norm{a_i}_{C^{q+2}(\overline{Q}_{R,S})}
		\leq M_a.
\]
	Let \(r\) and \(s_0\) satisfy
	\eqref{eq:inner-radii}--\eqref{eq:radial-admissibility}.
	For \((x,\sigma)\in\overline{P}_{r,s_0}\), consider
	\begin{equation}
		\label{eq:radial-ode}
		\frac{\mathrm d H}{\mathrm dt}
		=
		\sum_{k=1}^{n-1}
		x_k a_k(tx,H),
		\qquad
		H(0;x,\sigma)=\sigma,
		\qquad
		t\in[0,1].
	\end{equation}
	Then the solution is defined on the full interval
	\([0,1]\), depends \(C^{q+2}\)-smoothly on
	\((t,x,\sigma)\), and satisfies
	\begin{equation}
		\label{eq:H-domain-bound}
		\abs{H(t;x,\sigma)-\sigma}
		\leq
		\sqrt{n-1}\,rM_a.
	\end{equation}
	Moreover, with
	\[
		\Phi(x,\sigma)
		=
		\bigl(
			x,H(1;x,\sigma)
		\bigr),
\]
	the map
	\[
	\Phi:
	P_{r,s_0}\longrightarrow
	V_\Phi:=\Phi(P_{r,s_0})
	\]
	is a \(C^{q+2}\)-diffeomorphism,
	\[
	\overline{V}_\Phi
	=
	\Phi(\overline{P}_{r,s_0})
	\Subset
	Q_{R,S},
	\]
	and, for
	\[
	\Lambda
	:=
	\sqrt{n-1}\,rM_a,
	\]
	one has
	\begin{equation}
		\label{eq:Hsigma-bounds}
		\e^{-\Lambda}
		\leq
		H_\sigma(t;x,\sigma)
		\leq
		\e^\Lambda.
	\end{equation}
	Finally, there exists
	\[
	C_{\mathrm{fl}}
	=
	C_{\mathrm{fl}}(n,q,r,s_0,M_a)>0
	\]
	such that
	\begin{align}
		&\norm{H}_{C^{q+2}([0,1]\times\overline{P}_{r,s_0})}
		+
		\norm{(H_\sigma)^{-1}}_
		{C^{q+1}([0,1]\times\overline{P}_{r,s_0})}
		\nonumber\\
		&\qquad
		+
		\norm{\Phi}_{C^{q+2}(\overline{P}_{r,s_0})}
		+
		\norm{\Phi^{-1}}_{C^{q+2}(\overline{V}_\Phi)}
		\leq
		C_{\mathrm{fl}}.
		\label{eq:flow-Cq-bound}
	\end{align}
\end{lemma}

\begin{proof}
	For \(t\in[0,1]\),
	\[
	\norm{tx}\leq r<R,
	\]
	and, as long as the solution remains in \(Q_{R,S}\),
	\begin{align*}
		\abs{H(t;x,\sigma)-\sigma}
		&\leq
		\int_0^t
		\sum_{k=1}^{n-1}
		\abs{x_k}
		\abs{
			a_k
			\bigl(
				\tau x,H(\tau;x,\sigma)
			\bigr)
		}
		\,\mathrm d\tau\\
		&\leq
		\sqrt{n-1}\,rM_a.
	\end{align*}
	Condition \eqref{eq:radial-admissibility} therefore prevents the
	solution from reaching the boundary of \(Q_{R,S}\), proves
	\eqref{eq:H-domain-bound}, and gives existence on the full transport
	interval uniformly on \(\overline{P}_{r,s_0}\).

	Differentiation with respect to \(\sigma\) yields
	\[
		\frac{\mathrm d H_\sigma}{\mathrm dt}
		=
		A(t;x,\sigma)H_\sigma,
		\qquad
		H_\sigma(0;x,\sigma)=1,
\]
	where
	\[
		A(t;x,\sigma)
		=
		\sum_{k=1}^{n-1}
		x_k
		\partial_s a_k
		\bigl(
			tx,H(t;x,\sigma)
		\bigr).
\]
	Since \(\abs{A(t;x,\sigma)}\leq\Lambda\),
	\[
		H_\sigma(t;x,\sigma)
		=
		\exp
		\left(
			\int_0^t
			A(\tau;x,\sigma)\,\mathrm d\tau
		\right),
\]
	which proves \eqref{eq:Hsigma-bounds}.  Thus, for every fixed \(x\),
	the map \(\sigma\mapsto H(1;x,\sigma)\) is strictly increasing.
	Since the first component of \(\Phi\) is \(x\), the map \(\Phi\) is
	injective, and
	\[
	\det\D\Phi(x,\sigma)
	=
	H_\sigma(1;x,\sigma)>0.
	\]
	The inverse function theorem and injectivity show that \(\Phi\) is a
	diffeomorphism onto \(V_\Phi\).  The strict inequalities in
	\eqref{eq:inner-radii}--\eqref{eq:radial-admissibility}, together with
	\eqref{eq:H-domain-bound}, imply
	\[
	\Phi(\overline{P}_{r,s_0})
	\Subset
	Q_{R,S}.
	\]

	It remains to justify the stated higher-order bounds.  For each
	multiindex \(\alpha\) with
	\(1\leq\abs{\alpha}\leq q+2\), the parameter derivative
	\[
	Z_\alpha
	=
	\D_{x,\sigma}^\alpha H
	\]
	satisfies a linear variational equation
	\begin{equation}
		\label{eq:parameter-variation}
		\frac{\mathrm d Z_\alpha}{\mathrm dt}
		=
		A(t;x,\sigma)Z_\alpha
		+
		R_\alpha(t;x,\sigma).
	\end{equation}
	The inhomogeneity \(R_\alpha\) is a finite sum of products of
	derivatives of the coefficients \(a_i\) of order at most
	\(\abs{\alpha}\) and parameter derivatives of \(H\) of order strictly
	smaller than \(\abs{\alpha}\).  More precisely, once all derivatives of
	orders below \(m\) are bounded, every term in \(R_\alpha\) with
	\(\abs{\alpha}=m\) is uniformly bounded by a constant depending only on
	\(n,q,r,s_0,M_a\) and the previously obtained bounds.  The
	variation-of-constants formula for \eqref{eq:parameter-variation},
	\eqref{eq:Hsigma-bounds}, and induction on \(m\) therefore give uniform
	bounds for all parameter derivatives of \(H\) up to order \(q+2\).
	Time derivatives of the same total order follow from repeated
	differentiation of \eqref{eq:radial-ode}.  This proves the first and
	third terms in \eqref{eq:flow-Cq-bound}.

	The bound for \((H_\sigma)^{-1}\) follows by differentiating the
	reciprocal and using \eqref{eq:Hsigma-bounds}.  Finally, the triangular
	form of \(\Phi\), the same lower bound for \(H_\sigma\), and repeated
	implicit differentiation of
	\[
	H(1;x,\sigma)=\zeta
	\]
	give the stated \(C^{q+2}\)-bound for \(\Phi^{-1}\).

\end{proof}

\begin{lemma}
	\label{lem:radial-frobenius}
	Let \(0\leq q\leq n-1\), let the vector fields \(Y_i\) be given by
	\eqref{eq:graph-frame}, and assume
	\[
		\max_{1\leq i\leq n-1}
		\norm{a_i}_{C^{q+2}(\overline{Q}_{R,S})}
		\leq M_a.
\]
	Let \(r\) and \(s_0\) satisfy
	\eqref{eq:inner-radii}--\eqref{eq:radial-admissibility}, and set
	\[
	P_{r,s_0}
	=
	B_r^{\,n-1}\times(-s_0,s_0).
	\]
	Then there exist an open set
	\[
	V_\Phi\Subset Q_{R,S},
	\]
	a \(C^{q+2}\)-diffeomorphism
	\[
	\Phi:
	P_{r,s_0}\longrightarrow V_\Phi,
	\]
	a function \(h\in C^{q+2}(V_\Phi)\), and a constant
	\[
	C_h
	=
	C_h(n,q,r,s_0,M_a)>0
	\]
	such that
	\begin{equation}
		\label{eq:hs-two-sided}
		\e^{-\Lambda}
		\leq
		\partial_s h
		\leq
		\e^\Lambda
		\quad
		\text{on }V_\Phi,
		\quad
		\Lambda
		:=
		\sqrt{n-1}\,rM_a,
	\end{equation}
	and
	\begin{equation}
		\label{eq:Yh-bound}
		\max_{1\leq i\leq n-1}
		\norm{Y_i h}_{C^q(\overline{V}_\Phi)}
		\leq
		C_h
		\eps_q
		\bigl(
		\Delta;\overline{Q}_{R,S}
		\bigr).
	\end{equation}
	If
	\[
	\eps_q
	\bigl(
	\Delta;\overline{Q}_{R,S}
	\bigr)
	=
	0,
	\]
	then
	\[
	Y_i h=0,
	\quad
	i=1,\ldots,n-1.
	\]
	In this case, \(h\) is a submersion whose level sets are local integral
	manifolds of \(\Delta\).
\end{lemma}

\begin{proof}
	Let \(H\), \(\Phi\), and \(V_\Phi\) be supplied by
	Lemma~\ref{lem:radial-flow-regularity}.  In particular,
	\eqref{eq:Hsigma-bounds} and \eqref{eq:flow-Cq-bound} hold, and
	\(\Phi^{-1}\in C^{q+2}(\overline V_\Phi)\).

	Define \(h\) on \(V_\Phi\) by
	\begin{equation}
		\label{eq:h-definition}
		h\bigl(\Phi(x,\sigma)\bigr)
		=
		\sigma.
	\end{equation}
	Differentiation with respect to \(\sigma\) gives
	\[
		\bigl(
		\partial_s h
		\bigr)
		\bigl(
		\Phi(x,\sigma)
		\bigr)
		=
		\frac{1}
		{H_\sigma(1;x,\sigma)}.
\]
	Thus \eqref{eq:Hsigma-bounds} implies
	\eqref{eq:hs-two-sided}.
	
	We now pull the normalized graph frame back through \(\Phi\).  Define
	\begin{equation}
		\label{eq:pullback-frame}
		\widetilde Y_i
		=
		\D\Phi^{-1}
		\bigl(
		Y_i\circ\Phi
		\bigr)
		=
		\partial_{x_i}
		+
		\widetilde a_i(x,\sigma)\partial_\sigma.
	\end{equation}
	A direct calculation gives
	\begin{equation}
		\label{eq:atilde}
		\widetilde a_i(x,\sigma)
		=
		\frac{
			a_i
			\bigl(
			x,H(1;x,\sigma)
			\bigr)
			-
			\partial_{x_i}H(1;x,\sigma)
		}{
			H_\sigma(1;x,\sigma)
		}.
	\end{equation}
	
	Uniqueness of solutions of \eqref{eq:radial-ode} gives the scaling
	identity
	\[
		H(t;\lambda x,\sigma)
		=
		H(\lambda t;x,\sigma),
		\quad
		0\leq t,\lambda\leq1.
\]
	In particular,
	\[
	H(1;\lambda x,\sigma)
	=
	H(\lambda;x,\sigma).
	\]
	Differentiating this identity with respect to \(\lambda\) at
	\(\lambda=1\), and using \eqref{eq:radial-ode}, yields
	\[
	\sum_{i=1}^{n-1}
	x_i
	\partial_{x_i}H(1;x,\sigma)
	=
	\sum_{i=1}^{n-1}
	x_i
	a_i
	\bigl(
	x,H(1;x,\sigma)
	\bigr).
	\]
	Substitution into \eqref{eq:atilde} gives the radial gauge condition
	\begin{equation}
		\label{eq:radial-gauge}
		\sum_{i=1}^{n-1}
		x_i\widetilde a_i(x,\sigma)
		=
		0.
	\end{equation}
	
	Write
	\[
		[\widetilde Y_i,\widetilde Y_j]
		=
		\widetilde F_{ij}(x,\sigma)\partial_\sigma.
\]
	Naturality of Lie brackets and
	\[
	\D\Phi\,\partial_\sigma
	=
	H_\sigma(1;x,\sigma)\partial_s
	\]
	imply the exact transformation law
	\begin{equation}
		\label{eq:F-transform}
		\widetilde F_{ij}(x,\sigma)
		=
		\frac{
			F_{ij}
			\bigl(
			x,H(1;x,\sigma)
			\bigr)
		}{
			H_\sigma(1;x,\sigma)
		}.
	\end{equation}
	Using \eqref{eq:flow-Cq-bound}, the chain rule, and
	\eqref{eq:F-transform}, we obtain
	\begin{equation}
		\label{eq:Ftilde-bound}
		\max_{1\leq i,j\leq n-1}
		\norm{\widetilde F_{ij}}_
		{C^q(\overline{P}_{r,s_0})}
		\leq
		C_F
		\eps_q
		\bigl(
		\Delta;\overline{Q}_{R,S}
		\bigr),
	\end{equation}
	where
	\[
	C_F
	=
	C_F(n,q,r,s_0,M_a).
	\]
	
	The next identity is the key quantitative step. Radial transport
chooses a gauge in which the coefficients of the pulled-back frame have no
radial component. In that gauge, the remaining coefficients are determined
by integrals of the transverse Lie-bracket components. Consequently, small
curvature of the distribution produces small directional errors for \(h\).

The radial gauge \eqref{eq:radial-gauge} yields an exact representation
	of the coefficients \(\widetilde a_i\).  Differentiating
	\eqref{eq:radial-gauge} with respect to \(x_i\) and \(\sigma\) gives
	\[
	\sum_{j=1}^{n-1}
	x_j
	\partial_{x_i}\widetilde a_j
	=
	-\widetilde a_i,
	\quad
	\sum_{j=1}^{n-1}
	x_j
	\partial_\sigma\widetilde a_j
	=
	0.
	\]
	Consequently,
	\begin{equation}
		\label{eq:radial-differential-identity}
		\sum_{j=1}^{n-1}
		x_j\widetilde F_{ji}
		=
		\sum_{j=1}^{n-1}
		x_j\partial_{x_j}\widetilde a_i
		+
		\widetilde a_i.
	\end{equation}
	Applying \eqref{eq:radial-differential-identity} at \(tx\) gives
	\[
	\frac{\mathrm d}{\mathrm dt}
	\left[
	t\widetilde a_i(tx,\sigma)
	\right]
	=
	t
	\sum_{j=1}^{n-1}
	x_j
	\widetilde F_{ji}(tx,\sigma).
	\]
	Integration over \(t\in[0,1]\) yields
	\begin{equation}
		\label{eq:radial-integral-formula}
		\widetilde a_i(x,\sigma)
		=
		\int_0^1
		t
		\sum_{j=1}^{n-1}
		x_j
		\widetilde F_{ji}(tx,\sigma)
		\,\mathrm dt.
	\end{equation}
	
	Differentiating \eqref{eq:radial-integral-formula} under the integral
	sign for all multiindices of order at most \(q\) gives
	\begin{equation}
		\label{eq:atilde-Cq}
		\max_{1\leq i\leq n-1}
		\norm{\widetilde a_i}_
		{C^q(\overline{P}_{r,s_0})}
		\leq
		C_{\mathrm{rad}}
		\max_{1\leq i,j\leq n-1}
		\norm{\widetilde F_{ij}}_
		{C^q(\overline{P}_{r,s_0})},
	\end{equation}
	where
	\[
	C_{\mathrm{rad}}
	=
	C_{\mathrm{rad}}(n,q,r).
	\]
	Combining \eqref{eq:Ftilde-bound} and
	\eqref{eq:atilde-Cq} yields
	\begin{equation}
		\label{eq:atilde-defect-bound}
		\max_{1\leq i\leq n-1}
		\norm{\widetilde a_i}_
		{C^q(\overline{P}_{r,s_0})}
		\leq
		C_{\mathrm{rad}}C_F
		\eps_q
		\bigl(
		\Delta;\overline{Q}_{R,S}
		\bigr).
	\end{equation}
	
	Finally, by \eqref{eq:h-definition} and
	\eqref{eq:pullback-frame},
	\begin{equation}
		\label{eq:Yh-pullback}
		(Y_i h)\circ\Phi
		=
		\widetilde Y_i\sigma
		=
		\widetilde a_i.
	\end{equation}
	The composition estimates following from
	\eqref{eq:flow-Cq-bound} convert
	\eqref{eq:atilde-defect-bound} into
	\eqref{eq:Yh-bound}, with
	\[
	C_h
	=
	C_{\mathrm{comp}}C_{\mathrm{rad}}C_F,
	\]
	where
	\[
	C_{\mathrm{comp}}
	=
	C_{\mathrm{comp}}(n,q,r,s_0,M_a)
	\]
	controls composition with \(\Phi^{-1}\).
	
	If the defect vanishes, then
	\[
	\widetilde F_{ij}=0 
	\]
	for every \(i,j\).  Formula
	\eqref{eq:radial-integral-formula} then gives
	\[
	\widetilde a_i=0,
	\]
	and \eqref{eq:Yh-pullback} implies
	\[
	Y_i h=0.
	\]
	Since \(\partial_s h>0\), the function \(h\) is a submersion, and its
	level sets are local integral manifolds of \(\Delta\).
\end{proof}

\begin{remark}
	\label{rem:frobenius-context}
	Lemma~\ref{lem:radial-frobenius} is a finite-defect statement, distinct
	from quantitative exact Frobenius theorems and asymptotic involutivity
	criteria \cite{Street2011,LuzzattoTureliWar2019}. The radial identity
	\eqref{eq:radial-integral-formula} is a Poincar\'e-type homotopy formula;
	the contribution is its use to produce the higher-order annihilation estimate
	propagated below to coordinate, gain, residual, and stability margins.
\end{remark}
	
\section{Defect-to-margin approximate feedback linearization}
\label{sec:main-results}

We first record the operator identity that propagates the approximate
annihilation estimate of Lemma~\ref{lem:radial-frobenius} through the
observation chain.

\begin{lemma}
	\label{lem:commutator}
	Let \(X_j=\ad_f^jg\).  For every sufficiently smooth scalar function
	\(\varphi\) and every integer \(k\geq0\),
	\begin{equation}
		\label{eq:commutator-identity}
		L_gL_f^k\varphi
		=
		\sum_{r=0}^{k}
		(-1)^r
		\binom{k}{r}
		L_f^{k-r}L_{X_r}\varphi.
	\end{equation}
	More generally, whenever all the indicated vector fields are defined,
	\begin{equation}
		\label{eq:shifted-commutator-identity}
		L_{X_j}L_f^k\varphi
		=
		\sum_{r=0}^{k}
		(-1)^r
		\binom{k}{r}
		L_f^{k-r}L_{X_{j+r}}\varphi.
	\end{equation}
\end{lemma}

\begin{proof}
	Since
	\[
	L_{X_j}L_f
	=
	L_fL_{X_j}
	-
	L_{[f,X_j]}
	=
	L_fL_{X_j}
	-
	L_{X_{j+1}},
	\]
	formula \eqref{eq:shifted-commutator-identity} follows by induction on
	\(k\).  Equation \eqref{eq:commutator-identity} is obtained by setting
	\(j=0\).
\end{proof}

For the function \(h\) supplied by
Lemma~\ref{lem:radial-frobenius}, define the observation map
\begin{equation}
	\label{eq:observation-map}
	T_h(\xi)
	=
	\begin{bmatrix}
		h(\xi)&
		L_fh(\xi)&
		\cdots&
		L_f^{n-1}h(\xi)
	\end{bmatrix}^{\!\top}.
\end{equation}
Let
\begin{equation}
	\label{eq:Brunovsky-matrices}
	\Ac
	=
	\begin{bmatrix}
		0&1&0&\cdots&0\\
		0&0&1&\cdots&0\\
		\vdots&&\ddots&\ddots&\vdots\\
		0&\cdots&0&0&1\\
		0&\cdots&0&0&0
	\end{bmatrix},
	\quad
	\Bc
	=
	\begin{bmatrix}
		0\\
		\vdots\\
		0\\
		1
	\end{bmatrix}
\end{equation}
denote the controllable integrator-chain matrices.

\subsection*{What the main theorem provides}

The observation map \(T_h\) uses successive derivatives of the output
\(h\) along the uncontrolled drift. Its Jacobian \(\D T_h\) converts
small changes of the physical state into changes of the observation
coordinates. A positive lower bound for its smallest singular value
prevents loss of local rank and gives a quantitative inverse bound. The
\emph{feedback gain} \(L_g L_f^{n-1}h\) is the input coefficient in
the last observation-coordinate equation, namely
\[
\dot z_n=L_f^nh+(L_gL_f^{n-1}h)u,
\qquad z_n=L_f^{n-1}h.
\]
A positive lower bound for its absolute value makes the feedback division
regular. For an exact linearizing output, all lower input coefficients
\(L_gL_f^k h\), \(k<n-1\), vanish, and the feedback gain is the coefficient
of the input in the \(n\)th time derivative of the output. With a nonzero
defect, the actual relative degree of \(h\) may be smaller than \(n\).
The observation coordinates are successive drift derivatives, not
necessarily successive time derivatives along the controlled trajectories.
The lower input coefficients remain small and create a controlled residual.

The theorem separates these conclusions into four assertions: approximate
annihilation, coordinate invertibility and injectivity, feedback-gain
regularity, and a defect-dependent transformed normal form. Its constants
depend on fixed a priori bounds, not on an uncontrolled inverse or a hidden
choice of a local coordinate neighborhood.

\begin{theorem}
	\label{thm:near-feedback-linearization}
	Consider system \eqref{eq:system} on \(Q_{R,S}\). Suppose that
	Assumptions~\ref{ass:regularity}--\ref{ass:transversality} hold.
	Let \(P_{r,s_0}\) satisfy
	\eqref{eq:inner-radii}--\eqref{eq:radial-admissibility}, and define
	\[
		\eps
		:=
		\eps_{n-1}
		\bigl(
		\Delta;\overline{Q}_{R,S}
		\bigr).
\]
	Set
	\[
		\Lambda
		=
		\sqrt{n-1}\,rM_a,
		\quad
		\theta_0
		=
		\gamma\e^{-\Lambda}.
\]
	There exist positive constants
	\[
		C_{\mathrm{ann}},
		\quad
		C_a,
		\quad
		C_g,
		\quad
		d_0,
		\quad
		C_d,
		\quad
		C_r,
		\quad
		M_T,
		\quad
		M_{n,1},
\]
	depending only on the fixed data
	\[
	n,\ R,\ S,\ r,\ s_0,\ M_a,\ M_f,\ M_B,\ M_X,\ \beta,\ \gamma,
	\]
	and a threshold
	\begin{equation}
		\label{eq:epsilon-star}
		\eps_*
		=
		\min
		\left\{
		\frac{\theta_0}{2C_g},
		\frac{d_0}{2C_d}
		\right\}
		>0
	\end{equation}
	such that, whenever
	\[
	0\leq\eps<\eps_*,
	\]
	the following conclusions hold. Define
	\begin{equation}
		\label{eq:inverse-margin}
		m_\eps
		:=
		d_0-C_d\eps
		\geq
		\frac{d_0}{2},
	\end{equation}
	and set
	\begin{equation}
		\label{eq:inverse-radii}
		\begin{aligned}
			\rho_\Phi
			&:=
			\min
			\left\{
				\frac r2,
				\frac{s_0}{2(1+\sqrt{n-1}\,M_a)}
			\right\},
			\\
			\rho_\eps
			&:=
			\min
			\left\{
				\rho_\Phi,
				\frac{m_\eps}{2M_T}
			\right\}.
		\end{aligned}
	\end{equation}
	Set also
	\[
		V
		:=
		B_{\rho_\eps}(\xi_0).
\]
	Then \(\overline V\Subset V_\Phi\).
	
	\begin{enumerate}[label=(\alph*),leftmargin=*]
		\item
		\label{item:approx-annihilation}
		There exists a function \(h\in C^{n+1}(V_\Phi)\) satisfying
		\begin{equation}
			\label{eq:Xjh-Cn}
			\max_{0\leq j\leq n-2}
			\norm{L_{X_j}h}_{C^{n-1}(\overline V)}
			\leq
			C_{\mathrm{ann}}\eps.
		\end{equation}
		
		\item
		\label{item:regular-map}
		The observation map satisfies the quantitative Jacobian estimate
		\begin{equation}
			\label{eq:DT-margin}
			\sigma_{\min}
			\bigl(
			\D T_h(\xi)
			\bigr)
			\geq
			m_\eps
			\geq
			\frac{d_0}{2},
			\qquad
			\xi\in V.
		\end{equation}
		Moreover, for every \(\xi,\eta\in V\),
		\begin{equation}
			\label{eq:Th-bi-Lipschitz}
			\frac{m_\eps}{2}
			\norm{\xi-\eta}
			\leq
			\norm{T_h(\xi)-T_h(\eta)}
			\leq
			M_T\norm{\xi-\eta}.
		\end{equation}
		Consequently,
		\begin{equation}
			\label{eq:Th-diffeomorphism}
			T_h:
			V\longrightarrow T_h(V)
		\end{equation}
		is a \(C^2\)-diffeomorphism onto the open set \(T_h(V)\), and its
		inverse satisfies
		\begin{equation}
			\label{eq:Th-inverse-Lipschitz}
			\norm{T_h^{-1}(z)-T_h^{-1}(w)}
			\leq
			\frac{2}{m_\eps}
			\norm{z-w},
			\qquad
			z,w\in T_h(V).
		\end{equation}
		
		\item
		\label{item:gain-margin}
		The feedback gain satisfies
		\begin{equation}
			\label{eq:gain-margin}
			\abs{
				L_gL_f^{n-1}h(\xi)
			}
			\geq
			\theta_0-C_g\eps
			\geq
			\frac{\theta_0}{2},
			\quad
			\xi\in V.
		\end{equation}
		
		\item
		\label{item:residual-form}
		The functions \(L_f^nh\) and \(L_gL_f^{n-1}h\) are \(C^1\) on
		\(V_\Phi\), and
		\begin{equation}
			\label{eq:Lfn-C1-uniform}
			\norm{L_f^nh}_{C^1(\overline V_\Phi)}
			\leq
			M_{n,1}.
		\end{equation}
		Hence, under the regular \(C^1\) feedback
		\begin{equation}
			\label{eq:linearizing-feedback}
			u
			=
			\frac{
				v-L_f^nh(\xi)
			}{
				L_gL_f^{n-1}h(\xi)
			},
		\end{equation}
		the dynamics in the coordinates
		\[
		z=T_h(\xi)
		\]
		take the form
		\begin{equation}
			\label{eq:near-Brunovsky}
			\dot z
			=
			\Ac z+\Bc v+r_\eps(z,v),
		\end{equation}
		where
		\begin{equation}
			\label{eq:residual-bound}
			\norm{r_\eps(z,v)}
			\leq
			C_r\eps
			\left(
			\abs{v}
			+
			\abs{
				L_f^nh
				\bigl(
				T_h^{-1}(z)
				\bigr)
			}
			\right)
		\end{equation}
		for every \(z\in T_h(V)\).
		In particular, if
		\begin{equation}
			\label{eq:Mn-definition}
			M_n
			:=
			\sup_{\xi\in V}
			\abs{L_f^nh(\xi)}
			<\infty,
		\end{equation}
		then
		\begin{equation}
			\label{eq:residual-uniform}
			\norm{r_\eps(z,v)}
			\leq
			C_r\eps
			\bigl(
			\abs{v}+M_n
			\bigr).
		\end{equation}
	\end{enumerate}
	
	If \(\eps=0\), then \(r_\eps\equiv0\), and
	\eqref{eq:near-Brunovsky} reduces to the exact Brunovsk\'y form.
\end{theorem}

\begin{proof}
	Apply Lemma~\ref{lem:radial-frobenius} with \(q=n-1\).  It provides
	\(h\in C^{n+1}(V_\Phi)\) such that
	\begin{equation}
		\label{eq:Yih-main}
		\max_{1\leq i\leq n-1}
		\norm{Y_i h}_{C^{n-1}(\overline V_\Phi)}
		\leq
		C_h\eps
	\end{equation}
	and
	\begin{equation}
		\label{eq:hs-main}
		\e^{-\Lambda}
		\leq
		\partial_sh
		\leq
		\e^\Lambda.
	\end{equation}
	
	For \(j=0,\ldots,n-2\), Assumption~\ref{ass:characteristic-frame}
	gives
	\[
	L_{X_j}h
	=
	\sum_{i=1}^{n-1}
	b_{ji}L_{Y_i}h.
	\]
	The \(C^{n-1}\) product estimate, together with
	\eqref{eq:B-bounds} and \eqref{eq:Yih-main}, yields
	\begin{equation}
		\label{eq:Xj-annihilation-bound}
		\max_{0\leq j\leq n-2}
		\norm{L_{X_j}h}_{C^{n-1}(\overline V_\Phi)}
		\leq
		C_{\mathrm{ann}}\eps,
	\end{equation}
	where \(C_{\mathrm{ann}}\) depends only on
	\(n\), \(M_B\), and \(C_h\).  This proves
	\eqref{eq:Xjh-Cn}.
	
	For \(k=0,\ldots,n-2\), define
	\[
		a_k^\sharp
		:=
		L_gL_f^kh.
\]
	By Lemma~\ref{lem:commutator},
	\begin{equation}
		\label{eq:ak-expansion}
		a_k^\sharp
		=
		\sum_{r=0}^{k}
		(-1)^r
		\binom{k}{r}
		L_f^{k-r}L_{X_r}h.
	\end{equation}
	For every integer \(0\leq\ell\leq n-1\), the operator
	\(L_f^\ell\) satisfies an estimate of the form
	\begin{equation}
		\label{eq:Lf-operator-bound}
		\norm{L_f^\ell\psi}_{C^0(\overline V_\Phi)}
		\leq
		C_{f,\ell}
		\norm{\psi}_{C^\ell(\overline V_\Phi)},
	\end{equation}
	where \(C_{f,\ell}\) depends only on \(n\), \(\ell\), and the
	\(C^{\ell-1}\)-bound for \(f\) when \(\ell\geq1\) (with
	\(C_{f,0}=1\)); these quantities are controlled by
	\eqref{eq:field-bounds}.  Hence
	\eqref{eq:Xj-annihilation-bound} and
	\eqref{eq:ak-expansion} imply
	\begin{equation}
		\label{eq:ak-small}
		\max_{0\leq k\leq n-2}
		\norm{a_k^\sharp}_{C^0(\overline V_\Phi)}
		\leq
		C_a\eps.
	\end{equation}
	
	We next estimate the feedback gain.  Set
	\[
		\theta
		:=
		L_{X_{n-1}}h.
\]
	By \eqref{eq:Xn-decomposition},
	\[
		\theta
		=
		\sum_{i=1}^{n-1}
		c_iL_{Y_i}h
		+
		\tau\partial_sh.
\]
	Using \eqref{eq:Yih-main},
	\eqref{eq:hs-main}, and
	\eqref{eq:transversality-margin}, there exists
	\(C_\theta>0\), depending only on the fixed data, such that
	\begin{equation}
		\label{eq:theta-lower}
		\abs{\theta(\xi)}
		\geq
		\theta_0-C_\theta\eps,
		\quad
		\xi\in V_\Phi.
	\end{equation}
	
	Let
	\[
		b
		:=
		L_gL_f^{n-1}h.
\]
	Formula \eqref{eq:commutator-identity} gives
	\[
		b
		=
		(-1)^{n-1}\theta
		+
		\rho_b,
\]
	where
	\[
		\rho_b
		=
		\sum_{r=0}^{n-2}
		(-1)^r
		\binom{n-1}{r}
		L_f^{n-1-r}L_{X_r}h.
\]
	Equations \eqref{eq:Xj-annihilation-bound} and
	\eqref{eq:Lf-operator-bound} yield
	\[
		\norm{\rho_b}_{C^0(\overline V_\Phi)}
		\leq
		C_b\eps.
\]
	Therefore
	\[
		\abs{b(\xi)}
		\geq
		\theta_0
		-
		(C_\theta+C_b)\eps.
\]
	Defining
	\[
		C_g
		:=
		C_\theta+C_b
\]
	gives the first inequality in
	\eqref{eq:gain-margin}.  The second follows from
	\eqref{eq:epsilon-star}.
	
We now derive a quantitative lower bound for the Jacobian of \(T_h\).
Define
\[
	\mathcal A_{k\ell}
	=
	L_{X_{n-1-\ell}}L_f^kh,
	\quad
	k,\ell=0,\ldots,n-1.
\]
If \(k<\ell\), then
\[
n-1-\ell+k
\leq
n-2.
\]
Formula \eqref{eq:shifted-commutator-identity} and
\eqref{eq:Xj-annihilation-bound} therefore imply that
\begin{equation}
	\label{eq:A-above}
	\abs{\mathcal A_{k\ell}}
	\leq
	C_{\mathcal A}\eps,
	\quad
	k<\ell,
\end{equation}
for some constant \(C_{\mathcal A}>0\) depending only on the fixed data.
If \(k=\ell\), the same identity gives
\begin{equation}
	\label{eq:A-diagonal}
	\mathcal A_{kk}
	=
	(-1)^k\theta+\rho_{kk},
	\quad
	\abs{\rho_{kk}}
	\leq
	C_{\mathcal A}\eps.
\end{equation}
The regularity assumptions and the uniform \(C^n\)-bound for \(h\)
furnished by Lemma~\ref{lem:radial-frobenius} provide a constant
\(M_{\mathcal A}>0\), independent of \(\eps\), such that
\[
	\norm{\mathcal A(\xi)}
	\leq
	M_{\mathcal A},
	\quad
	\xi\in V_\Phi.
\]

Introduce the lower-triangular comparison matrix
\begin{equation}
	\label{eq:A0-matrix}
	(\mathcal A_0)_{k\ell}
	=
	\begin{cases}
		\mathcal A_{k\ell},
		&
		k>\ell,
		\\[1mm]
		(-1)^k\theta,
		&
		k=\ell,
		\\[1mm]
		0,
		&
		k<\ell.
	\end{cases}
\end{equation}
Equations \eqref{eq:A-above} and \eqref{eq:A-diagonal} yield
\[
	\norm{\mathcal A-\mathcal A_0}
	\leq
	C_0\eps,
\]
where \(C_0>0\) depends only on \(n\) and \(C_{\mathcal A}\).
Moreover, after increasing \(M_{\mathcal A}\) if necessary,
\[
	\norm{\mathcal A_0(\xi)}
	\leq
	M_{\mathcal A},
	\quad
	\xi\in V_\Phi.
\]

Since \(\mathcal A_0\) is lower triangular,
\begin{equation}
	\label{eq:detA0}
	\det\mathcal A_0
	=
	(-1)^{n(n-1)/2}\theta^n.
\end{equation}
By multilinearity of the determinant in its columns, the determinant is
Lipschitz continuous on norm-bounded subsets of
\(\R^{n\times n}\). Indeed, each column of \(\mathcal A\) and
\(\mathcal A_0\) has norm at most \(M_{\mathcal A}\), and replacing the
columns one at a time gives
\begin{align}
	\abs{
		\det\mathcal A
		-
		\det\mathcal A_0
	}
	&\leq
	nM_{\mathcal A}^{n-1}
	\norm{\mathcal A-\mathcal A_0}
	\nonumber\\
	&\leq
	C_{\det}\eps,
	\label{eq:det-perturbation}
\end{align}
where
\[
	C_{\det}
	:=
	nM_{\mathcal A}^{n-1}C_0.
\]
Combining \eqref{eq:detA0} and
\eqref{eq:det-perturbation}, we obtain
\begin{equation}
	\label{eq:detA-bound}
	\left|
	\det\mathcal A
	-
	(-1)^{n(n-1)/2}\theta^n
	\right|
	\leq
	C_{\det}\eps.
\end{equation}

Since \(C_g=C_\theta+C_b\geq C_\theta\), condition
\(\eps<\eps_*\) implies
\[
\theta_0-C_\theta\eps
\geq
\frac{\theta_0}{2}
>
0.
\]
Therefore, by \eqref{eq:theta-lower},
\[
	\abs{\theta}^n
	\geq
	(\theta_0-C_\theta\eps)^n.
\]
The convexity of \(x\mapsto x^n\) on \([0,\infty)\) gives
\begin{equation}
	\label{eq:theta-convexity}
	(\theta_0-C_\theta\eps)^n
	\geq
	\theta_0^n
	-
	n\theta_0^{n-1}C_\theta\eps.
\end{equation}
It follows from \eqref{eq:detA-bound}--\eqref{eq:theta-convexity} that
\[
	\abs{\det\mathcal A}
	\geq
	\theta_0^n
	-
	C_{\mathcal D}\eps,
\]
where
\[
	C_{\mathcal D}
	:=
	n\theta_0^{n-1}C_\theta
	+
	C_{\det}.
\]

For every \(n\times n\) matrix \(M\), the singular values satisfy
\[
\abs{\det M}
=
\prod_{j=1}^n\sigma_j(M)
\leq
\sigma_{\min}(M)\norm{M}^{n-1}.
\]
Consequently,
\[
	\sigma_{\min}(\mathcal A)
	\geq
	\frac{
		\theta_0^n-C_{\mathcal D}\eps
	}{
		M_{\mathcal A}^{n-1}
	}.
\]

Let
\[
	\mathcal X
	=
	\bigl[
	X_{n-1}\ X_{n-2}\ \cdots\ X_0
	\bigr].
\]
Relative to the frame
\[
\bigl[
Y_1\ \cdots\ Y_{n-1}\ \partial_s
\bigr],
\]
the coefficient matrix of \(\mathcal X\) has the block form
\[
\begin{bmatrix}
	c & \widehat B\\
	\tau & 0
\end{bmatrix},
\qquad
\widehat B
=
B^\top J,
\]
where \(J\in\R^{(n-1)\times(n-1)}\) is the reversal permutation
matrix. Equivalently, the columns of \(\widehat B\) are the coefficient
vectors of \(X_{n-2},\ldots,X_0\) in the frame
\(Y_1,\ldots,Y_{n-1}\). Since \(J\) is orthogonal,
\[
\sigma_{\min}(\widehat B)
=
\sigma_{\min}(B)
\geq
\beta.
\]
Moreover,
\[
\left|
\det
\begin{bmatrix}
	c & \widehat B\\
	\tau & 0
\end{bmatrix}
\right|
=
\abs{\tau}\,
\abs{\det\widehat B}
>
0.
\]
Assumptions~\ref{ass:characteristic-frame} and
\ref{ass:transversality} therefore imply that
\(\mathcal X(\xi)\) is nonsingular on \(Q_{R,S}\).
Furthermore, by \eqref{eq:field-bounds}, there exists a constant
\(M_{\mathcal X}>0\), depending only on the fixed data, such that
\[
	\norm{\mathcal X(\xi)}
	\leq
	M_{\mathcal X},
	\qquad
	\xi\in Q_{R,S}.
\]

By construction,
\[
	\mathcal A
	=
	\D T_h\,\mathcal X.
\]
Hence
\[
\D T_h
=
\mathcal A\mathcal X^{-1},
\]
and therefore
\begin{align}
	\sigma_{\min}(\D T_h)
	&\geq
	\sigma_{\min}(\mathcal A)
	\sigma_{\min}(\mathcal X^{-1})
	\nonumber\\
	&=
	\frac{
		\sigma_{\min}(\mathcal A)
	}{
		\norm{\mathcal X}
	}
	\nonumber\\
	&\geq
	\frac{
		\theta_0^n-C_{\mathcal D}\eps
	}{
		M_{\mathcal A}^{n-1}M_{\mathcal X}
	}.
	\label{eq:DT-lower-explicit}
\end{align}
Define
\[
	d_0
	:=
	\frac{
		\theta_0^n
	}{
		M_{\mathcal A}^{n-1}M_{\mathcal X}
	},
	\quad
	C_d
	:=
	\frac{
		C_{\mathcal D}
	}{
		M_{\mathcal A}^{n-1}M_{\mathcal X}
	}.
\]
The preceding estimate holds on all of \(V_\Phi\). With
\(m_\eps\) defined by \eqref{eq:inverse-margin}, it proves
\eqref{eq:DT-margin} once the domain \(V\) has been selected.

Since \(h\in C^{n+1}(V_\Phi)\), the regularity assumptions imply that
\(T_h\in C^2(V_\Phi)\). The uniform bounds supplied by
Lemma~\ref{lem:radial-flow-regularity} and
Assumption~\ref{ass:regularity} therefore provide a constant
\(M_T\geq1\), depending only on the fixed data, such that
\begin{equation}
	\label{eq:Th-C2-bound}
	\sup_{\xi\in V_\Phi}
	\max
	\left\{
		\norm{\D T_h(\xi)},
		\norm{\D^2T_h(\xi)}
	\right\}
	\leq
	M_T.
\end{equation}
We next verify that the radius \(\rho_\Phi\) in
\eqref{eq:inverse-radii} satisfies
\begin{equation}
	\label{eq:rhoPhi-inclusion}
	\overline{B}_{\rho_\Phi}(\xi_0)
	\Subset
	V_\Phi.
\end{equation}
By the definition of \(\rho_\Phi\),
\[
\rho_\Phi\leq\frac r2<r,
\qquad
(1+\sqrt{n-1}\,M_a)\rho_\Phi
\leq\frac{s_0}{2}<s_0.
\]
Thus the inclusion has a strict margin even when \(M_a=0\).
Indeed, in the adapted coordinates \(\xi_0=(0,0)\). If
\(\norm{(x,\zeta)}\leq\rho_\Phi\), then \(\norm{x}<r\), and
\eqref{eq:H-domain-bound} gives
\[
H(1;x,-s_0)
\leq
-s_0+\sqrt{n-1}\,M_a\norm{x}
<
-\rho_\Phi
\leq
\zeta
\]
and
\[
\zeta
\leq
\rho_\Phi
<
s_0-\sqrt{n-1}\,M_a\norm{x}
\leq
H(1;x,s_0).
\]
The strict monotonicity of \(\sigma\mapsto H(1;x,\sigma)\) therefore
shows that \((x,\zeta)=\Phi(x,\sigma)\) for a unique
\(\sigma\in(-s_0,s_0)\), proving \eqref{eq:rhoPhi-inclusion}.

Let \(V=B_{\rho_\eps}(\xi_0)\), with \(\rho_\eps\) defined by
\eqref{eq:inverse-radii}. The ball \(V\) is convex and
\(\overline V\Subset V_\Phi\). For \(\xi,\eta\in V\), set
\(\zeta_t:=\eta+t(\xi-\eta)\). The fundamental theorem of calculus gives
\begin{align*}
T_h(\xi)-T_h(\eta)
={}&
\D T_h(\xi_0)(\xi-\eta)
\\
&+
\int_0^1
\bigl[
\D T_h(\zeta_t)-\D T_h(\xi_0)
\bigr]
(\xi-\eta)
\,\mathrm dt.
\end{align*}
Every \(\zeta_t\) lies within distance \(\rho_\eps\) of \(\xi_0\).
Thus \eqref{eq:Th-C2-bound} yields
\[
\norm{
\D T_h(\zeta_t)-\D T_h(\xi_0)
}
\leq
M_T\rho_\eps
\leq
\frac{m_\eps}{2}.
\]
Together with
\(\sigma_{\min}(\D T_h(\xi_0))\geq m_\eps\), this yields the lower
bound in \eqref{eq:Th-bi-Lipschitz}; the upper bound follows directly
from \eqref{eq:Th-C2-bound}. Thus \(T_h\) is injective on \(V\).
Since \(\det\D T_h\neq0\) throughout \(V\), it is a local
\(C^2\)-diffeomorphism at every point. Injectivity then implies
\eqref{eq:Th-diffeomorphism}, and the lower estimate in
\eqref{eq:Th-bi-Lipschitz} gives
\eqref{eq:Th-inverse-Lipschitz}.

The uniform bounds supplied by Lemma~\ref{lem:radial-flow-regularity}
and the construction of \(h\) in Lemma~\ref{lem:radial-frobenius},
together with the
\(C^n\)-bound for \(f\) in Assumption~\ref{ass:regularity},
provide a constant \(M_{n,1}>0\), depending only on the fixed data,
such that
\[
	\norm{L_f^nh}_{C^1(\overline V_\Phi)}
	\leq
	M_{n,1}.
\]
The same regularity assumptions imply that
\(L_gL_f^{n-1}h\in C^1(V_\Phi)\). This proves
\eqref{eq:Lfn-C1-uniform} and the regularity assertion in
item~\ref{item:residual-form}.

Finally, define
\[
	z_i
	=
	L_f^{i-1}h,
	\quad
	i=1,\ldots,n.
\]
Along the trajectories of \eqref{eq:system},
\begin{align}
	\dot z_i
	&=
	z_{i+1}
	+
	a_{i-1}^\sharp u,
	&&
	i=1,\ldots,n-1,
	\label{eq:z-first}\\
	\dot z_n
	&=
	L_f^nh
	+
	bu.
	\label{eq:z-last}
\end{align}
Substituting the feedback \eqref{eq:linearizing-feedback} into
\eqref{eq:z-first}--\eqref{eq:z-last} yields
\begin{equation}
	\label{eq:residual-explicit}
	r_\eps(z,v)
	=
	\begin{bmatrix}
		a_0^\sharp\\
		a_1^\sharp\\
		\vdots\\
		a_{n-2}^\sharp\\
		0
	\end{bmatrix}
	\frac{
		v
		-
		L_f^nh
		\bigl(
		T_h^{-1}(z)
		\bigr)
	}{
		b
		\bigl(
		T_h^{-1}(z)
		\bigr)
	},
	\quad
	z\in T_h(V).
\end{equation}
The gain margin \eqref{eq:gain-margin} and the preceding regularity
properties imply that the feedback
\eqref{eq:linearizing-feedback}, the residual \(r_\eps\), and the
closed-loop vector field are locally \(C^1\) on their respective domains.
From \eqref{eq:ak-small},
\begin{equation}
	\label{eq:a-vector-bound}
	\left\|
	\begin{bmatrix}
		a_0^\sharp&
		\cdots&
		a_{n-2}^\sharp
	\end{bmatrix}^{\!\top}
	\right\|
	\leq
	\sqrt{n-1}\,C_a\eps.
\end{equation}
Combining \eqref{eq:a-vector-bound} with the gain estimate
\eqref{eq:gain-margin}, we obtain
\[
	\norm{r_\eps(z,v)}
	\leq
	\frac{
		2\sqrt{n-1}\,C_a
	}{
		\theta_0
	}
	\eps
	\left(
	\abs{v}
	+
	\abs{
		L_f^nh
		\bigl(
		T_h^{-1}(z)
		\bigr)
	}
	\right).
\]
Thus \eqref{eq:residual-bound} holds with
\[
	C_r
	:=
	\frac{
		2\sqrt{n-1}\,C_a
	}{
		\theta_0
	}.
\]
Estimate \eqref{eq:residual-uniform} follows immediately from
\eqref{eq:Mn-definition}.
\end{proof}
\subsection*{How to read and use the quantitative bounds}

The construction has a concrete order. One first chooses an adapted chart
and checks that the first \(n-1\) control brackets span a uniformly
transverse distribution. The graph coefficients \(a_i\) then give the
Frobenius defect \(\eps\) through ordinary differentiation. Solving the
scalar radial equation \eqref{eq:radial-ode} yields the output \(h\). The
observation coordinates and the feedback gain can now be calculated
and compared with the margins in Theorem~\ref{thm:near-feedback-linearization}.
Once the latter are positive, feedback \eqref{eq:linearizing-feedback} is
well-defined on the specified neighborhood and the controlled residual
estimate \eqref{eq:residual-bound} becomes available.

There are two distinct kinds of numerical information in the theorem. The
positive constants \(d_0\) and \(\theta_0\) are reference margins obtained
from the uniform frame and transversality data. The constants multiplying
\(\eps\) arise by tracking derivatives through radial transport,
composition, iterated commutators, determinant estimates, and the inverse
map. They are determined by the stated a priori bounds through these
estimates, even when the general expressions are deliberately left in
functional form. For a concrete low-dimensional system, direct evaluation of
the Jacobian and gain often yields sharper closed-form margins, as in
Section~\ref{sec:example}.

A lower bound for \(\sigma_{\min}(\D T_h)\) alone says only that the map
is locally nonsingular at each point. The additional estimate
\eqref{eq:Th-bi-Lipschitz} certifies injectivity throughout a ball and
controls its inverse there. This distinction matters when a feedback
implementation must recover the physical state from transformed
coordinates, rather than apply the inverse function theorem at an
unspecified point.

The constants in Theorem~\ref{thm:near-feedback-linearization} are
constructive through the radial-transport, composition, determinant, and
inverse-map estimates. Section~\ref{sec:example} shows how the general margins
can be evaluated in closed form.

\begin{remark}
	\label{rem:novelty}
	Homotopy and least-squares approaches
	\cite{BanaszukHauser1996,BanaszukSwiechHauser1996,SluisEtAl1996}
	provide approximate linearizing coordinates and quantify normal-form
	perturbations or proximity to integrability. Theorem~\ref{thm:near-feedback-linearization}
	establishes a complementary implementation-level result: one
	graph-normalized \(C^{n-1}\) defect yields simultaneous lower margins for the
	observation-map Jacobian and the feedback gain, together with a
	controlled injectivity neighborhood, the residual estimate, and the
	closed-loop defect threshold in Corollary~\ref{cor:stability}.
\end{remark}

\subsection*{From a residual bound to stability}

A controllable chain of integrators can be stabilized by selecting
\(v=Kz\) so that \(\Ac+\Bc K\) is Hurwitz. This nominal choice is not
by itself a stability proof for the nonlinear system: the residual also
affects the closed-loop dynamics. The decisive observation is that, near a
drift equilibrium, \(L_f^n h\) vanishes at the equilibrium and grows at
most linearly with \(\norm z\). The residual estimate therefore becomes
\(\norm{r_\eps(z,Kz)}\leq\mathrm{const}\cdot\eps\norm z\).
A quadratic Lyapunov function for the chosen Hurwitz matrix absorbs this
term whenever the explicit defect threshold is satisfied. The conclusion
is local exponential stability in both transformed and original states.

The following consequence is stated for an equilibrium of the drift. A
controlled equilibrium satisfying
\(f(\xi_\star)+g(\xi_\star)u_\star=0\) is reduced to this case by
\(\widetilde u=u-u_\star\) and \(\widetilde f=f+gu_\star\), provided the
hypotheses of Theorem~\ref{thm:near-feedback-linearization} hold for the
shifted pair \((\widetilde f,g)\).

\begin{corollary}
	\label{cor:stability}
	Assume the hypotheses of
	Theorem~\ref{thm:near-feedback-linearization}, and let
	\(\xi_\star\in V\) satisfy \(f(\xi_\star)=0\). After adding a constant
	to \(h\), assume without loss of generality that
	\(T_h(\xi_\star)=0\). Let \(v=Kz\) be such that
	\(F:=\Ac+\Bc K\) is Hurwitz, and let \(P=P^\top>0\) solve
	\[
		F^\top P+PF=-Q,
		\qquad Q=Q^\top>0.
	\]
	Define the uniform local drift constant
	\begin{equation}
		\label{eq:Ln-uniform}
		L_n^{\mathrm{unif}}
		:=
		\frac{4M_{n,1}}{d_0}.
	\end{equation}
	Then, for every \(z\in T_h(V)\),
	\begin{equation}
		\label{eq:cn-Lipschitz}
		\abs{
			L_f^nh
			\bigl(
				T_h^{-1}(z)
			\bigr)
		}
		\leq
		L_n^{\mathrm{unif}}\norm{z}.
	\end{equation}
	The equilibrium \(\xi_\star\) of the resulting closed-loop system is
	locally exponentially stable whenever
	\begin{equation}
		\label{eq:defect-stability-threshold}
		\eps
		<
		\min
		\left\{
			\eps_*,
			\frac{
				\lambda_{\min}(Q)
			}{
				2\norm{P}C_r
				\bigl(
					\norm{K}+L_n^{\mathrm{unif}}
				\bigr)
			}
		\right\}.
	\end{equation}
\end{corollary}

\begin{proof}
	Since \(f(\xi_\star)=0\), one has
	\[
	L_f^kh(\xi_\star)=0,
	\qquad
	k=1,\ldots,n.
	\]
	In particular, the function
	\[
		\psi_n(z)
		:=
		L_f^nh
		\bigl(
			T_h^{-1}(z)
		\bigr)
\]
	satisfies \(\psi_n(0)=0\). For \(z\in T_h(V)\),
	Theorem~\ref{thm:near-feedback-linearization},
	\eqref{eq:Lfn-C1-uniform}, and
	\eqref{eq:Th-inverse-Lipschitz} give
	\begin{align*}
		\abs{\psi_n(z)}
		&\leq
		M_{n,1}
		\norm{T_h^{-1}(z)-T_h^{-1}(0)}
		\\
		&\leq
		\frac{2M_{n,1}}{m_\eps}\norm{z}
		\leq
		\frac{4M_{n,1}}{d_0}\norm{z}.
	\end{align*}
	Thus \eqref{eq:cn-Lipschitz} holds with the uniform constant
	\eqref{eq:Ln-uniform}, which depends only on the fixed data of
	Theorem~\ref{thm:near-feedback-linearization}. The feedback
	\eqref{eq:linearizing-feedback} with \(v=Kz\) satisfies
	\[
	u(\xi_\star)=0,
	\]
	and, by the regularity conclusion of
	Theorem~\ref{thm:near-feedback-linearization}, defines a locally
	Lipschitz closed-loop vector field near \(z=0\).

	Since \(T_h(V)\) is open and contains the origin, choose
	\(\delta>0\) such that \(\overline B_\delta\subset T_h(V)\).

	The residual estimate \eqref{eq:residual-bound}, the feedback \(v=Kz\),
	and \eqref{eq:cn-Lipschitz} give
	\[
		\norm{r_\eps(z,Kz)}
		\leq
		C_r\eps
		\bigl(
			\norm{K}+L_n^{\mathrm{unif}}
		\bigr)
		\norm{z},
		\qquad
		z\in B_\delta.
\]
	For
	\[
	W(z)=z^\top Pz,
	\]
	we obtain
	\begin{align}
		\dot W
		&=
		-z^\top Qz
		+
		2z^\top P r_\eps(z,Kz)
		\nonumber\\
		&\leq
		-\alpha_\eps
		\norm{z}^2,
		\label{eq:Wdot}
	\end{align}
	where
	\[
		\alpha_\eps
		:=
		\lambda_{\min}(Q)
		-
		2\norm{P}C_r\eps
		\bigl(
			\norm{K}+L_n^{\mathrm{unif}}
		\bigr).
\]
	Condition \eqref{eq:defect-stability-threshold} implies
	\(\alpha_\eps>0\).

	Choose \(c>0\) so small that
	\[
		\Omega_c
		:=
		\bigl\{
			z\in\R^n:
			W(z)\leq c
		\bigr\}
		\subset
		B_\delta.
\]
	On the boundary of \(\Omega_c\),
	\(\dot W<0\), so \(\Omega_c\) is positively invariant.  Along every
	trajectory starting in \(\Omega_c\),
	\[
	\dot W
	\leq
	-\frac{\alpha_\eps}{\lambda_{\max}(P)}W,
	\]
	and therefore
	\[
	W(z(t))
	\leq
	\exp
	\left(
		-\frac{\alpha_\eps}{\lambda_{\max}(P)}t
		\right)
	W(z(0)).
	\]
	Together with
	\[
	\lambda_{\min}(P)\norm{z}^2
	\leq
	W(z)
	\leq
	\lambda_{\max}(P)\norm{z}^2,
	\]
	this proves local exponential stability of \(z=0\).
	Finally, the local \(C^2\)-diffeomorphism
	\(T_h:V\to T_h(V)\) and its inverse are locally Lipschitz near the
	equilibrium, so the same exponential-stability property holds for
	\(\xi_\star\) in the original coordinates.

\end{proof}

\begin{remark}
	\label{rem:interpretation}
	Once \(K\), \(P\), and \(Q\) are fixed, the threshold gives a uniform
	admissible defect for the class of systems satisfying the stated geometric
	and regularity bounds; a larger nominal Lyapunov margin permits a larger
	defect.
\end{remark}

\subsection*{Exact pointwise margins at a drift equilibrium}

The radial construction has an additional property at its center: the
annihilation errors vanish there exactly, even when the defect on the
surrounding chart is not small. If the center is also a drift equilibrium,
this property is inherited by the observation chain. The resulting
pointwise regularity is consistent with the classical local approximate
linearization framework of Krener~\cite{Krener1984}; the radial construction
additionally supplies a defect-dependent bound on the nonlinear residual.

\begin{corollary}
\label{cor:radial-center-stability}
Suppose Assumptions~\ref{ass:regularity}--\ref{ass:transversality} hold,
with the inner radii chosen as in \eqref{eq:radial-admissibility}, and let
\(f(\xi_0)=0\). Let \(h\) be the radially constructed function from
Lemma~\ref{lem:radial-frobenius} with \(q=n-1\), and let
\(\eps=\eps_{n-1}(\Delta;\overline Q_{R,S})\).
No smallness condition on \(\eps\) is imposed. Then \(T_h(\xi_0)=0\) and
\begin{equation}
\label{eq:center-exact-margins}
\begin{aligned}
L_gL_f^{n-1}h(\xi_0)&=(-1)^{n-1}\tau(\xi_0),\\
\abs{\det\D T_h(\xi_0)}&=
\frac{\abs{\tau(\xi_0)}^{n-1}}{\abs{\det B(\xi_0)}}.
\end{aligned}
\end{equation}
For every \(K\) such that \(F=\Ac+\Bc K\) is Hurwitz, there exists
an open neighborhood of \(\xi_0\) on which \(T_h\) is a \(C^2\)-diffeomorphism
onto its image and the feedback \eqref{eq:linearizing-feedback} with
\(v=Kz\) is regular. In these coordinates the dynamics have the form
\eqref{eq:near-Brunovsky}, with
\begin{equation}
\label{eq:center-quadratic-residual}
\norm{r_\eps(z,Kz)}\leq C_K\eps\norm{z}^2
\end{equation}
near \(z=0\), where \(C_K>0\) depends only on \(K\) and the fixed data
of Theorem~\ref{thm:near-feedback-linearization}. In particular, \(\xi_0\)
is locally exponentially stable under this feedback.
\end{corollary}

\begin{proof}
The radial integral formula \eqref{eq:radial-integral-formula} gives
\(\widetilde a_i(0,0)=0\). By \eqref{eq:Yh-pullback},
\(L_{Y_i}h(\xi_0)=0\) for every \(i\). Since the solution of
\eqref{eq:radial-ode} at \(x=0\) is \(H(t;0,\sigma)=\sigma\),
\eqref{eq:h-definition} gives \(h(\xi_0)=0\) and
\(\partial_sh(\xi_0)=1\). The frame decompositions in
Assumptions~\ref{ass:characteristic-frame} and \ref{ass:transversality}
therefore yield
\[
L_{X_j}h(\xi_0)=0\quad(0\leq j\leq n-2),
\qquad L_{X_{n-1}}h(\xi_0)=\tau(\xi_0).
\]
Moreover, \(f(\xi_0)=0\) implies \(L_f^k h(\xi_0)=0\) for
\(1\leq k\leq n\), hence \(T_h(\xi_0)=0\). For any sufficiently
smooth function \(\psi\), \(L_f^\ell\psi(\xi_0)=0\) when \(\ell\geq1\).
Applying this observation to \eqref{eq:commutator-identity} gives the
first identity in \eqref{eq:center-exact-margins} and
\(a_k^\sharp(\xi_0)=0\) for \(0\leq k\leq n-2\).

Consider the matrix \(\mathcal A=\D T_h\,\mathcal X\) used in the
proof of Theorem~\ref{thm:near-feedback-linearization}. Formula
\eqref{eq:shifted-commutator-identity} shows that at \(\xi_0\) every
entry above its diagonal vanishes, while its diagonal entries are
\((-1)^k\tau(\xi_0)\), \(k=0,\ldots,n-1\). Hence
\[
\abs{\det\mathcal A(\xi_0)}=\abs{\tau(\xi_0)}^n.
\]
The normalized graph frame has determinant one in the adapted chart.
The block decomposition of \(\mathcal X\) in the proof of the theorem
therefore gives
\(\abs{\det\mathcal X(\xi_0)}=\abs{\tau(\xi_0)}\abs{\det B(\xi_0)}\).
Dividing the two determinant identities proves the second identity in
\eqref{eq:center-exact-margins}.

Both margins in \eqref{eq:center-exact-margins} are positive in absolute
value. In particular, \(\abs{b(\xi_0)}\geq\gamma\), where
\(b=L_gL_f^{n-1}h\), and
\[
\abs{\det\D T_h(\xi_0)}\geq\frac{\gamma^{n-1}}{M_B^{n-1}}.
\]
The uniform derivative bounds for \(h\) from Lemma~\ref{lem:radial-flow-regularity}
 and Lemma~\ref{lem:radial-frobenius}, together with
Assumption~\ref{ass:regularity}, control \(\norm{\D T_h}\),
\(\norm{\D^2 T_h}\), \(\norm{\D b}\), and \(\norm{L_f^nh}_{C^1}\)
on \(\overline V_\Phi\), independently of \(\eps\). The determinant
bound thus supplies a positive lower bound for
\(\sigma_{\min}(\D T_h(\xi_0))\) depending only on the fixed data.
By shrinking to a ball \(V_0\Subset V_\Phi\) about \(\xi_0\), the same
Jacobian-variation argument as in Theorem~\ref{thm:near-feedback-linearization}
ensures that \(T_h\) is injective there and that its inverse has a
Lipschitz bound depending only on the fixed data. We also choose \(V_0\)
so that \(\abs b\geq\gamma/2\) there.

The estimate \eqref{eq:Xj-annihilation-bound} follows directly from
Lemma~\ref{lem:radial-frobenius} and Assumption~\ref{ass:characteristic-frame},
without any restriction on \(\eps\). For \(k\leq n-2\), the expansion
\eqref{eq:ak-expansion} and its first derivatives involve at most
\(k+1\leq n-1\) derivatives of the annihilation errors. The product
rule and the uniform bounds on \(f\) consequently give
\[
\max_{0\leq k\leq n-2}\norm{a_k^\sharp}_{C^1(\overline V_\Phi)}
\leq C_{a,1}\eps,
\]
where \(C_{a,1}\) depends only on the fixed data. Since
\(a_k^\sharp(\xi_0)=0\), the mean-value estimate on the convex ball
\(V_0\) and the inverse Lipschitz bound imply
\[
\abs{a_k^\sharp(T_h^{-1}(z))}\leq C\eps\norm z,
\qquad z\in T_h(V_0),
\]
with a uniform constant \(C\). Likewise, \(L_f^nh(\xi_0)=0\) gives
\(\abs{L_f^nh(T_h^{-1}(z))}\leq C'\norm z\) on \(T_h(V_0)\).
Substitution into the algebraic residual identity
\eqref{eq:residual-explicit}, with \(v=Kz\) and \(\abs b\geq\gamma/2\),
proves \eqref{eq:center-quadratic-residual}.

For \(P=P^\top>0\) solving \(F^\top P+PF=-Q\), \(Q=Q^\top>0\),
the quadratic Lyapunov function \(W(z)=z^\top Pz\) satisfies
\[
\dot W\leq-\lambda_{\min}(Q)\norm z^2
+2\norm P C_K\eps\norm z^3.
\]
For every fixed finite defect, a sufficiently small neighborhood of the
origin makes the cubic term at most half the negative quadratic term.
A positively invariant Lyapunov sublevel set inside this neighborhood
then gives exponential decay, as in Corollary~\ref{cor:stability}.
The regular local coordinate change transfers this conclusion to
\(\xi_0\).
\end{proof}

Corollary~\ref{cor:radial-center-stability} distinguishes pointwise
regularity at a specially located equilibrium from uniform regularity
on a prescribed neighborhood. Its local stabilization neighborhood may
shrink as the defect grows. The small-defect condition in
Theorem~\ref{thm:near-feedback-linearization} instead provides simultaneous
uniform margins on the specified ball, and Corollary~\ref{cor:stability}
applies to any drift equilibrium in that ball, not just the radial center.

\section{A vehicle-inspired phenomenological lateral-guidance model}
\label{sec:example}

This example shows why positive pointwise rank at an equilibrium does not
settle uniform feedback regularity over a finite operating region. It also
makes the geometric defect directly visible in the equations. We consider a
lateral-guidance model with a yaw-rate-dependent correction; the coefficient
of that correction will serve as the noninvolutivity parameter. The model is
simple enough for closed-form differentiation, while the generated
distribution is genuinely nonintegrable for every nonzero parameter.

Consider the following vehicle-inspired phenomenological model at constant
forward speed \(v_0>0\). It isolates a weak rate-dependent kinematic mismatch
while retaining closed-form Lie-bracket and feedback-linearization
calculations:
\begin{equation}
	\label{eq:vehicle-system}
	\begin{aligned}
		\dot y
		&=
		v_0\sin\psi
		+
		\frac{\mu}{3}r^3,
		\\
		\dot\psi
		&=
		r,
		\\
		\dot r
		&=
		-ar+bu,
	\end{aligned}
	\quad
	a>0,
	\quad
	b>0.
\end{equation}
Here \(y\), \(\psi\), \(r\), and \(u\) denote lateral displacement,
heading error, yaw rate, and the control command. The parameter \(\mu\) measures a phenomenological cubic rate correction.
The example isolates the structural effect of this term on exact and
approximate feedback linearization.

With \(\xi=[y\ \psi\ r]^\top\), the drift and input vector fields are
\begin{equation}
	\label{eq:vehicle-fields}
	f(\xi)
	=
	\begin{bmatrix}
		v_0\sin\psi+\dfrac{\mu}{3}r^3\\[1mm]
		r\\
		-ar
	\end{bmatrix},
	\quad
	g
	=
	\begin{bmatrix}
		0\\
		0\\
		b
	\end{bmatrix}.
\end{equation}
The first two iterated Lie brackets are
\[
\begin{aligned}
	X_1=[f,g]
	&=
	\begin{bmatrix}
		-b\mu r^2&-b&ab
	\end{bmatrix}^{\!\top},\\
	X_2=[f,X_1]
	&=
	\begin{bmatrix}
		b\bigl(v_0\cos\psi+a\mu r^2\bigr)&-ab&a^2b
	\end{bmatrix}^{\!\top}.
\end{aligned}
\]
Consequently,
\begin{equation}
	\label{eq:vehicle-rank-determinant}
	\det
	\begin{bmatrix}
		g&X_1&X_2
	\end{bmatrix}
	=
	b^3
	\bigl(
	v_0\cos\psi+2a\mu r^2
	\bigr).
\end{equation}

On the other hand,
\begin{equation}
	\label{eq:vehicle-noninvolutivity}
	[g,X_1]
	=
	\begin{bmatrix}
		-2b^2\mu r\\
		0\\
		0
	\end{bmatrix}.
\end{equation}
Thus, for every \(\mu\neq0\), the distribution
\[
\Delta
=
\spanop\{g,X_1\}
\]
is not involutive on any neighborhood containing points with \(r\neq0\).
Hence the system is not exactly state-feedback linearizable on such a
neighborhood, although the full-rank condition may remain uniformly
satisfied.

Introduce the adapted coordinates
\[
	x_1=\psi,
	\quad
	x_2=r,
	\quad
	s=y.
\]
A normalized graph frame of \(\Delta\) is
\[
	Y_1
	=
	\partial_\psi
	+
	\mu r^2\partial_y,
	\quad
	Y_2
	=
	\partial_r.
\]
Indeed,
\[
	g=bY_2,
	\quad
	X_1=-bY_1+abY_2.
\]
Moreover,
\[
	[Y_1,Y_2]
	=
	-2\mu r\,\partial_y.
\]

Fix an operating set
\[
\begin{gathered}
	\Omega_{\bar y,\bar\psi,\bar r}
	=
	\left\{
	\abs{y}\leq\bar y,\ 
	\abs{\psi}\leq\bar\psi,\ 
	\abs{r}\leq\bar r
	\right\},\\
	\bar y>0,\qquad
	0<\bar\psi<\frac{\pi}{2},\qquad
	\bar r>0.
\end{gathered}
\]
Under the \(C^q\)-norm convention
\eqref{eq:Cq-norm}, the graph-normalized defect satisfies
\[
	\eps_2
	\bigl(
	\Delta;
	\Omega_{\bar y,\bar\psi,\bar r}
	\bigr)
	=
	2\abs{\mu}
	\max\{1,\bar r\}.
\]
Unlike the constant-defect polynomial example, the present model has a
state-dependent Frobenius defect.  It therefore also illustrates the
higher-order control required in
Lemma~\ref{lem:radial-frobenius}.

The radial construction can again be evaluated in closed form.  Since
\[
a_1(\psi,r,y)=\mu r^2,
\quad
a_2(\psi,r,y)=0,
\]
the radial transport equation becomes
\[
\frac{\mathrm dH}{\mathrm dt}
=
\mu\psi r^2t^2,
\quad
H(0;\psi,r,\sigma)=\sigma.
\]
Hence
\[
H(1;\psi,r,\sigma)
=
\sigma+\frac{\mu}{3}\psi r^2,
\]
and the approximate first integral generated by
Lemma~\ref{lem:radial-frobenius} is
\begin{equation}
	\label{eq:vehicle-h}
	h(y,\psi,r)
	=
	y-\frac{\mu}{3}\psi r^2.
\end{equation}
Its annihilation errors are
\[
	Y_1h
	=
	\frac{2\mu}{3}r^2,
	\quad
	Y_2h
	=
	-\frac{2\mu}{3}\psi r,
\]
which are linear in the graph-normalized defect, together with all their
derivatives up to order two.

The observation chain associated with \eqref{eq:vehicle-h} is
\begin{equation}
	\label{eq:vehicle-observation-chain}
	\begin{aligned}
		z_1&=y-\frac{\mu}{3}\psi r^2,\\
		z_2&=v_0\sin\psi+\frac{2a\mu}{3}\psi r^2,\\
		z_3&=\frac{r}{3}
		\left(3v_0\cos\psi-4a^2\mu\psi r+2a\mu r^2\right).
	\end{aligned}
\end{equation}
Furthermore,
\begin{equation}
	\label{eq:vehicle-Lf3h}
	L_f^3h
	=
	\frac{r}{3}
	\left(
	8a^3\mu\psi r
	-
	10a^2\mu r^2
	-
	3av_0\cos\psi
	-
	3v_0r\sin\psi
	\right).
\end{equation}

The determinant of the observation-map Jacobian is
\begin{align}
	\det\D T_h
	={}&
	v_0^2\cos^2\psi
	-
	\frac{8a^2\mu v_0}{3}
	\psi r\cos\psi
	\nonumber\\
	&+
	\frac{4a\mu v_0}{3}
	\psi r^2\sin\psi
	+
	\frac{8a\mu v_0}{3}
	r^2\cos\psi
	\nonumber\\
	&+
	\frac{4a^2\mu^2}{3}r^4.
	\label{eq:vehicle-Jacobian}
\end{align}
Let \(c_\psi:=\cos\bar\psi>0\) and define
\[
	C_J
	:=
	\frac{4av_0}{3}
	\left(
		2a\bar\psi\bar r
		+
		\bar\psi\bar r^2\sin\bar\psi
		+
		2\bar r^2
	\right).
\]
Since the last term in \eqref{eq:vehicle-Jacobian} is nonnegative,
while the remaining defect-dependent terms are bounded in absolute
value by \(C_J\abs{\mu}\), it follows that
\[
	\det\D T_h
	\geq
	v_0^2c_\psi^2
	-
	C_J\abs{\mu}
	\qquad
	\text{on }
	\Omega_{\bar y,\bar\psi,\bar r}.
\]
Thus the observation map has a uniformly positive Jacobian determinant
on \(\Omega_{\bar y,\bar\psi,\bar r}\) whenever
\(\abs{\mu}<v_0^2c_\psi^2/C_J\).
A closed-form upper bound for the Frobenius norm of the Jacobian is
obtained directly from the observation chain. Define
\begin{align}
	\overline M_T(\mu)^2
	:={}&
	1
	+
	\left(
		\frac{\abs{\mu}\bar r^2}{3}
	\right)^2
	+
	\left(
		\frac{2\abs{\mu}\bar\psi\bar r}{3}
	\right)^2
	\nonumber\\
	&+
	\left(
		v_0+\frac{2a\abs{\mu}\bar r^2}{3}
	\right)^2
	+
	\left(
		\frac{4a\abs{\mu}\bar\psi\bar r}{3}
	\right)^2
	\nonumber\\
	&+
	\left(
		v_0\bar r\sin\bar\psi
		+
		\frac{4a^2\abs{\mu}\bar r^2}{3}
	\right)^2
	\nonumber\\
	&+
	\left(
		v_0
		+
		\frac{8a^2\abs{\mu}\bar\psi\bar r}{3}
		+
		2a\abs{\mu}\bar r^2
	\right)^2.
	\label{eq:vehicle-MT-closed}
\end{align}
Then
\[
\norm{\D T_h}_{\mathrm F}
\leq
\overline M_T(\mu)
\qquad
\text{on }
\Omega_{\bar y,\bar\psi,\bar r}.
\]
For the three singular values \(s_1\geq s_2\geq s_3\) of \(\D T_h\),
\[
s_1s_2\leq\frac{s_1^2+s_2^2}{2}
\leq\frac{\norm{\D T_h}_{\mathrm F}^2}{2}.
\]
Since \(\abs{\det\D T_h}=s_1s_2s_3\), this gives the closed-form
singular-value margin
\[
	\sigma_{\min}(\D T_h)
	\geq
	\frac{
		2\bigl(v_0^2c_\psi^2-C_J\abs{\mu}\bigr)
	}{
		\overline M_T(\mu)^2
	}.
\]

The input coefficients along the observation chain are
\[
	L_gh
	=
	-\frac{2b\mu}{3}\psi r,
	\quad
	L_gL_fh
	=
	\frac{4ab\mu}{3}\psi r,
\]
and
\[
	L_gL_f^2h
	=
	\frac{b}{3}
	\left(
	3v_0\cos\psi
	-
	8a^2\mu\psi r
	+
	6a\mu r^2
	\right).
\]
Define
\[
	\underline\beta_\mu
	:=
	v_0c_\psi
	-
	\frac{\abs{\mu}}{3}
	\left(
	8a^2\bar\psi\bar r
	+
	6a\bar r^2
	\right).
\]
Then
\[
	\abs{L_gL_f^2h}
	\geq
	b\underline\beta_\mu
	\quad
	\text{on }
	\Omega_{\bar y,\bar\psi,\bar r}.
\]

Similarly, \eqref{eq:vehicle-rank-determinant} gives
\begin{equation}
	\label{eq:vehicle-rank-margin}
	\abs{
		\det
		\begin{bmatrix}
			g&X_1&X_2
		\end{bmatrix}
	}
	\geq
	b^3
	\left(
	v_0c_\psi
	-
	2a\abs{\mu}\bar r^2
	\right).
\end{equation}
Therefore all three uniform margins on
\(\Omega_{\bar y,\bar\psi,\bar r}\) are positive if
\begin{equation}
	\label{eq:vehicle-mu-star}
	\abs{\mu}
	<
	\mu_\star
	:=
	\min 
	\left\{
	\frac{v_0c_\psi}{2a\bar r^2},
	\frac{
		3v_0c_\psi
	}{
		8a^2\bar\psi\bar r+6a\bar r^2
	},
	\frac{
		v_0^2c_\psi^2
	}{
		C_J
	}
	\right\}.
\end{equation}
At the origin, \(\det\D T_h=v_0^2\) and \(L_gL_f^2h=bv_0\), so
pointwise regularity holds for every fixed \(\mu\), as predicted by
Corollary~\ref{cor:radial-center-stability}. Condition
\eqref{eq:vehicle-mu-star} instead certifies uniform rank, Jacobian, and gain
margins on the whole operating set. For example, take
\[
	a=b=v_0=1,
	\qquad
	\bar y=1,
	\qquad
	\bar\psi=\bar r=0.3,
	\qquad
	\mu=0.1.
\]
Then \(\mu_\star\approx1.860\), while the lower bounds in
\eqref{eq:vehicle-rank-margin}, the gain estimate, and the Jacobian-determinant estimate
are approximately \(0.937\), \(0.913\), and \(0.864\), respectively. Moreover,
\eqref{eq:vehicle-MT-closed} gives
\(\sigma_{\min}(\D T_h)\geq0.5557\). This operating point illustrates that the
three certified margins remain quantitatively separated from zero for a
nonzero defect.
The inverse function theorem provides
\(U\Subset\operatorname{int}\Omega_{\bar y,\bar\psi,\bar r}\) such that
\(T_h:U\to T_h(U)\) is a local diffeomorphism; the transformed dynamics below
are considered on \(T_h(U)\).

Under the feedback
\[
	u
	=
	\frac{
		v-L_f^3h
	}{
		L_gL_f^2h
	},
\]
the transformed system becomes
\[
	\dot z
	=
	\Ac z+\Bc v+r_\mu(z,v),
\]
where
\begin{equation}
	\label{eq:vehicle-residual}
	r_\mu(z,v)
	=
	\begin{bmatrix}
		-\dfrac{2b\mu}{3}\psi r\\[1mm]
		\dfrac{4ab\mu}{3}\psi r\\[1mm]
		0
	\end{bmatrix}
	\frac{
		v-L_f^3h(\psi,r)
	}{
		L_gL_f^2h(\psi,r)
	},
\end{equation}
where \((y,\psi,r)=T_h^{-1}(z)\) and \(z\in T_h(U)\).

Set
\(
M_3(\mu):=\frac{\bar r}{3}
\bigl(8a^3\abs{\mu}\bar\psi\bar r+10a^2\abs{\mu}\bar r^2
+3av_0+3v_0\bar r\sin\bar\psi\bigr)
\), so \eqref{eq:vehicle-Lf3h} gives
\(\abs{L_f^3h}\leq M_3(\mu)\). Consequently, whenever
\(\underline\beta_\mu>0\),
\begin{equation}
	\label{eq:vehicle-residual-bound}
	\norm{r_\mu(z,v)}
	\leq
	\frac{
		2\abs{\mu}\bar\psi\bar r
		\sqrt{1+4a^2}
	}{
		3\underline\beta_\mu
	}
	\left(
	\abs{v}+M_3(\mu)
	\right).
\end{equation}
Fix any \(\mu_0\in(0,\mu_\star)\). On the parameter range
\(\abs{\mu}\leq\mu_0\), one has
\(\underline\beta_\mu\geq\underline\beta_{\mu_0}>0\) and
\(M_3(\mu)\leq M_3(\mu_0)\). Since
\[
\eps_2
=
2\abs{\mu}\max\{1,\bar r\},
\]
\eqref{eq:vehicle-residual-bound} yields the uniform estimate
\begin{equation}
	\label{eq:vehicle-residual-uniform-defect}
	\norm{r_\mu(z,v)}
	\leq
	C_{\mu_0}\eps_2
	\left(
	\abs{v}+M_3(\mu_0)
	\right),
\end{equation}
where
\[
	C_{\mu_0}
	:=
	\frac{
	\bar\psi\bar r\sqrt{1+4a^2}
	}{
	3\max\{1,\bar r\}\,\underline\beta_{\mu_0}
	}.
\]
Thus the residual is uniformly \(O(\eps_2)\) on every parameter range
strictly separated from the loss of the gain margin.

For \(v=Kz\) with \(\Ac+\Bc K\) Hurwitz,
Corollary~\ref{cor:stability} applies under
\eqref{eq:defect-stability-threshold}. At the origin, the assumptions of
Corollary~\ref{cor:radial-center-stability} hold on a sufficiently small
adapted neighborhood for every fixed \(\mu\). In fact, the factor \(\psi r\)
in \eqref{eq:vehicle-residual} and local invertibility of \(T_h\) give the
stronger estimate
\(\norm{r_\mu(z,Kz)}\leq C_{\mathrm{veh}}\abs{\mu}\norm{z}^3\) near the
origin, with a constant that may be chosen for each fixed \(\mu\).
Thus the Hurwitz linear part dominates the residual locally, independently
of the smallness of \(\abs{\mu}\). The operating-set margins above quantify
a different property: regularity and residual control throughout a finite
region, where the size of the defect matters.
	
\section{Conclusion}
\label{sec:conclusion}

This paper establishes a quantitative local extension of the classical
state-feedback linearization criterion. Within a fixed adapted chart, one
higher-order graph-normalized Frobenius defect yields an approximate
annihilator, lower margins for the observation-map Jacobian and the
feedback gain, a controlled injectivity neighborhood, and a residual
bound for the transformed Brunovsk\'y chain. The same estimates provide a
uniform sufficient condition for local exponential stabilization. At a drift
equilibrium located at the radial center, the exact pointwise margins and
the quadratic defect-dependent residual establish local exponential
stability without a small-defect hypothesis. The
vehicle-inspired example gives closed-form operating-set margins for
rank, coordinate regularity, feedback gain, and the residual, together with a
representative numerical operating point. At the origin of that model,
the residual is even cubic in the observation coordinates.

The analysis isolates the practical distinction between making a nonlinear
system nearly linear in some coordinates and certifying that those
coordinates, the associated feedback, and the stabilized dynamics all remain
regular. This distinction is reflected in separate positive margins for the
Jacobian and the feedback gain, together with a uniform residual
bound. These quantities can be evaluated analytically in low-dimensional
models and estimated systematically from a priori regularity data in the
general setting.

The local fixed-chart formulation also identifies natural extensions to
multi-input systems, coordinate-free defect norms, and optimization over
admissible adapted charts.


\end{document}